\documentclass[12pt,oneside]{amsart}

\usepackage[margin=1.1in]{geometry}
\usepackage{amsmath,amsfonts,amssymb,amsthm,mathtools}
\usepackage{microtype}
\usepackage[colorlinks=true,linkcolor=blue,citecolor=blue,urlcolor=blue]{hyperref}
\numberwithin{equation}{section}

\newtheorem{theorem}{Theorem}[section]
\newtheorem{proposition}[theorem]{Proposition}
\newtheorem{lemma}[theorem]{Lemma}
\newtheorem{corollary}[theorem]{Corollary}
\theoremstyle{definition}

\theoremstyle{remark}

\newcommand{\Z}{\mathbb Z}
\newcommand{\Q}{\mathbb Q}
\newcommand{\C}{\mathbb C}
\newcommand{\F}{\mathbb F}
\newcommand{\GL}{\operatorname{GL}}
\newcommand{\SL}{\operatorname{SL}}
\newcommand{\cL}{\mathcal L}
\newcommand{\cR}{\mathcal R}
\newcommand{\cV}{\mathcal V}
\newcommand{\cW}{\mathcal W}
\newcommand{\cC}{\mathcal C}
\newcommand{\ep}{\varepsilon}
\newcommand{\adj}{\operatorname{adj}}
\newcommand{\diag}{\operatorname{diag}}
\newcommand{\Res}{\operatorname{Res}}
\newcommand{\rank}{\operatorname{rank}}
\newcommand{\tr}{\operatorname{tr}}
\newcommand{\leg}[2]{\left(\frac{#1}{#2}\right)}
\newcommand{\sm}[1]{\left(\begin{smallmatrix}#1\end{smallmatrix}\right)}
\newcommand{\mat}[1]{\begin{pmatrix}#1\end{pmatrix}}

\title[Commutators in $\SL_n(\Z)$]{Every element of $\SL_n(\Z)$ is a commutator for $n\geq 3$}
\author{Gal Yehuda}
\address{Department of Mathematics, Yale University, New Haven, CT, USA}
\email{gal.yehuda@yale.edu}
\date{}
\hypersetup{pdftitle={Every element of SL(n,Z) is a commutator for n at least 3},
  pdfauthor={Gal Yehuda},pdfsubject={Commutator width of integral special linear groups}}

\begin{document}

\begin{abstract}
We prove that for $n\geq 3$, every element of $\SL_n(\Z)$ is a commutator.
\end{abstract}

\maketitle

\section{AI statement}

The result in this paper was obtained through a series of conversations
with ChatGPT 6.3 Astra. ChatGPT was also used to revise
this manuscript.

\section{Introduction}
Let $G$ be a group. Consider the commutator map
\[
              G\times G\longrightarrow G,\qquad
              (X,Y)\longmapsto [X,Y]=XYX^{-1}Y^{-1}.
\]
For $n\geq3$ every element of $\SL_n(\Z)$ is a product of commutators.
Indeed, the elementary matrices generate $\SL_n(\Z)$ and
$I+aE_{ij}=[I+aE_{ik},I+E_{kj}]$ for distinct $i,j,k$.

What is the smallest integer $k$ such that every element of
$\SL_n(\Z)$ is a product of at most $k$ commutators?
This number is called the commutator width of $\SL_n(\Z)$.

Dennis and Vaserstein \cite{DennisVaserstein1988} showed that
six commutators suffice for all sufficiently large $n$.
Avni and Meiri \cite[Theorem~1.2]{AvniMeiri2019} proved that
for $n\geq3$ the width of any word in $\SL_n(\Z)$ is bounded
in terms of $n$ alone.

Does a single commutator suffice? This question appears in
the introduction of \cite{AvniMeiri2019} and is attributed to Shalev
\cite[Problem~1.4]{Shalev2012} by Roy and Singh \cite[p.~2]{RoySingh2026}.
We give an affirmative answer.

\begin{theorem}\label{thm:main}
Let $n\geq 3$. For every $g\in\SL_n(\Z)$ there exist $X,Y\in\SL_n(\Z)$
such that $g=[X,Y]$.
\end{theorem}

Theorem~\ref{thm:main} implies Shalev's $p$-adic conjecture
\cite[Conjecture~1.3]{Shalev2012} for $n\geq3$. Stasinski
\cite[Proposition~6.2]{Stasinski2018} proved the case $n=2$, $p>3$.

\begin{corollary}\label{cor:padic}
For every prime $p$ and every $n\geq3$, every element of
$\SL_n(\Z_p)$ is a commutator in $\SL_n(\Z_p)$.
\end{corollary}

\begin{proof}
The elementary matrices generate $\SL_n(\Z/p^a\Z)$ for every
$a\geq1$, so $\SL_n(\Z)$ is dense in $\SL_n(\Z_p)$. The image of
the commutator map on $\SL_n(\Z_p)$ is compact, hence closed,
and contains this dense subgroup by Theorem~\ref{thm:main}.
\end{proof}

\subsection{How many conjugacy classes are needed?}
We have $g=[X,A]$ if and only if $gA=XAX^{-1}$. Thus our question
is equivalent to asking whether for every $g$ one can find a conjugacy
class $\cC$ such that $g\cC\cap\cC\neq\emptyset$. To what extent does
$\cC$ have to depend on $g$?

\begin{theorem}\label{thm:three}
Every $g\in\SL_3(\Z)$ is of the form $[X,A]$ with $X,A\in\SL_3(\Z)$
and $A$ of order three.
\end{theorem}

There are exactly two conjugacy classes of elements of order three in
$\SL_3(\Z)$, and both are needed. In fact, a finite union of conjugacy
classes suffices for the second factor if and only if it contains
both of them (Proposition~\ref{prop:necessary}).

Already in dimension four no finite collection of classes suffices,
even if we allow either factor to lie in the collection.

\begin{theorem}\label{thm:unbounded}
Suppose $n\geq 4$ is a power of two or twice an odd integer. For every
prime $p\equiv 1\pmod n$ there exists a cyclic matrix $g\in\SL_n(\Z)$
such that, whenever $g=[X,Y]$ in $\SL_n(\Z)$, each of the characteristic
polynomials of $X$ and $Y$ has a coefficient of absolute value at least $p$.
\end{theorem}

Here cyclic means that $v,gv,\ldots,g^{n-1}v$ form a basis of $\Q^n$
for some $v\in\Q^n$. In particular, taking $p>\binom{n}{n/2}$, we see
that both $X$ and $Y$ must have infinite order, since every eigenvalue
of a matrix of finite order has absolute value one.

\section{Idea of the proof}\label{sec:idea}

Let $g\in\SL_n(\Z)$. We seek $A,Y\in\SL_n(\Z)$ such that
\[
                          AY=YB,\qquad B=Ag.
\]
Indeed, this gives $g=[A^{-1},Y^{-1}]$. If an eigenspace of $g$
has codimension at most one, we can write down a commutator directly.
We explain the argument for the remaining matrices, starting with $n\geq4$.

Where should we begin our search for $A$ and $B$? They must have the
same characteristic polynomial, say $F$. Our freedom to choose $F$
will allow us to arrange integral conjugacy.

The proof has two parts. In the first, we reduce the problem
to finding two polynomials $F,q\in\Z[x]$ satisfying certain
arithmetic conditions. Here $F$ is the common characteristic
polynomial of $A$ and $B$, while $q$ describes the action of
the conjugating matrix $Y$ in suitable coordinates.

The second part is devoted to constructing these polynomials.
The main observation is that the determinant of $Y$ depends
on $F$ only through its remainder modulo $q$. This leaves us
free to vary the quotient, a freedom we shall use to make the
characteristic polynomials agree.

\subsection{Matching the characteristic polynomials}
Write $\chi_A(x)=\det(xI-A)$. In a basis $e_1,\ldots,e_n$ to be
chosen, we require
\[
             Be_i=A(ge_i)=e_{i+1}\qquad(1\leq i\leq n-2).
\]
This fixes all but two columns of $B$ and, in the domain basis
$ge_1,\ldots,ge_n$, all but two columns of $A$. We arrange that
$ge_1,\ldots,ge_{n-2}$ lie in the span of $e_1,\ldots,e_{n-1}$.
In both determinants the last row then has at most two nonzero
entries. Fixing the last row of $A$ and expanding along it makes
both characteristic polynomials affine in the remaining entries.

Write $F=x^n+f_{n-1}x^{n-1}+\cdots+f_1x+(-1)^n$.
Of the $2(n-1)$ free entries in the two columns, one is determined
by $\det A=1$. Requiring $\chi_A=F$ leaves $n-2$ parameters with
which to match the $n-1$ coefficients of $\chi_B$ with those of $F$.
We shall see that, apart from congruences, the only condition
on $F$ is a single linear equation
\[
                  \Psi(F)=a_1f_1+\cdots+a_{n-1}f_{n-1}+b=0.
\]

\subsection{Finding an integral conjugator}
The matrices we construct are cyclic over $\Q$, so equality of the
characteristic polynomials gives rational conjugacy. For a cyclic vector
$v$ the map $A^iv\mapsto x^i$ identifies $\Q^n$ with $\Q[x]/(F)$
and $A$ with multiplication by $x$. Doing the same for $B$, we obtain
two lattices $L_A,L_B$ in the same algebra, the images of $\Z^n$.

In these coordinates $Y$ commutes with multiplication by $x$, so it
is multiplication by its value at $1$. We want this multiplier to carry
$L_B$ onto $L_A$ and the corresponding matrix $Y$ to have determinant one.

We choose the two identifications to have determinants $K$ and
$S^{n-1}$, respectively, with $|K|$ prime and $S$ a nonzero integer.
The lattice $L_B$ contains $S$, while $L_A$ lies in $\Z[x]/(F)$.
Thus the multiplier must have the form $q/S$ with $q\in\Z[x]$.
For suitable integers $\beta,T$ we obtain
\[
    (q/S)L_B\subseteq L_A\quad\Longleftrightarrow\quad
    q(\beta)\equiv0\pmod K \quad\text{and}\quad q(T)\equiv0\pmod S.
\]
The determinant of multiplication by $q$ on $\Q[x]/(F)$ is the
resultant $\Res(F,q)$. Hence
\[
        \det Y=\frac{S^{n-1}}{K}\frac{\Res(F,q)}{S^n}
              =\frac{\Res(F,q)}{KS}.
\]
Thus the two congruences and the equality $\Res(F,q)=KS$ give
$Y\in\SL_n(\Z)$. This completes the reduction
(Proposition~\ref{prop:criterion}).

\subsection{Constructing the polynomials}
Why can we leave the linear equation to the end? Suppose we have
found $F_0$ and a monic $q$ with $\Res(F_0,q)=KS$, satisfying the
congruences of Proposition~\ref{prop:criterion}. These concern the
values of both polynomials at $\beta,T$ and the coefficients of $F_0$.

Up to sign, the resultant is the product of the values of $F_0$ at
the roots of $q$, counted with multiplicity. Thus among monic
polynomials of degree $n$ it depends only on the remainder modulo $q$.
Put
\begin{equation}\label{eq:idea-vary}
                    F=F_0+\tau xqH,\qquad \deg(xqH)<n.
\end{equation}
The factor $x$ fixes the constant term. We choose the integer $\tau$
to preserve the congruences. This leaves one linear equation,
$\Psi(F)=0$, in the $n-\deg q-1$ coefficients of $H\in\Z[x]$.
The number of variables explains the division into cases.

\smallskip
\noindent\emph{For $n\geq5$} we take $q$ quadratic for odd $n$ and
cubic for even $n$. In either case we are free to choose
both the constant and the linear term of $H$. If these enter
the linear equation with relatively prime coefficients, the
equation has an integral solution. We arrange this away from
a finite set of primes and solve the equation locally at the
remaining primes.

To see how, let $\rho$ be the remainder of $(-1)^nF_0$ modulo $q$.
We vary $q$ and reconstruct $F_0$ from the same remainder
as in \eqref{eq:F0}. Replacing $q$ by $q+t\rho$
preserves $\Res(q,\rho)=KS$ and makes the first two coefficients of
our equation affine functions $a+bt,c+dt$ of $t$. Apart from primes
in the denominators, any common prime divisor divides $ad-bc$.
We arrange that this determinant is nonzero and choose $t$ by the
Chinese remainder theorem.

\smallskip
\noindent\emph{For $n=4$} a quadratic $q$ leaves just one variable.
To solve $au=c$ we must make $c$ divisible by every prime power
dividing $a$. We first fix $a$ and then vary the remainder of $F_0$
by multiplying it by a unit of norm one in $\Q[x]/(q)$. We take $S=Kz^2$,
so that $KS$ is a square. This allows us to arrange that
$q=(x-\xi)^2$ modulo each new prime power dividing $a$. In the
quotient by $q$ we then have
\[
                      (1+(x-\xi))^m=1+m(x-\xi).
\]
Thus a congruence on a power of the unit becomes a linear congruence
on the exponent.

\smallskip
\noindent\emph{For $n=3$} a quadratic $q$ would leave no variable
in \eqref{eq:idea-vary}. Here we fix $F=x^3-1$. Matrices $A,B$ with
this characteristic polynomial are conjugate in $\SL_3(\Z)$ precisely
when $A-I$ and $B-I$ have the same rank modulo three. The problem
of matching characteristic polynomials leads to two divisibilities
in auxiliary integers $S,D,p,h$,
\[
       S\mid p^2+p+1,\qquad D\mid S^3+h^3,\qquad
       D\equiv hp\pmod S,\quad (S,h)=1.
\]
The first reads $S\mid D^2+hD+h^2$, while
$S^3+h^3=(S+h)(S^2-hS+h^2)$. The two quadratics differ only in the
sign of the linear term. This suggests taking $D=x_0$ and $S=x_1$ in
the recurrence $x_{j-1}x_{j+1}=x_j^2+(-1)^jhx_j+h^2$.

\subsection{Organization of the paper}
The reduction occupies Sections~\ref{sec:conjugacy}--\ref{sec:basis}.
We prove the criterion in a fixed basis, treat the exceptional cases
and then choose the basis.

The construction begins with a lemma on multiplicative orders
modulo primes (Section~\ref{sec:primes}). We construct the polynomials for $n\geq5$
in Sections~\ref{sec:norm} and~\ref{sec:large}, and for $n=4$ in
Sections~\ref{sec:quadratic}--\ref{sec:four}. The proof for $n=3$
in Section~\ref{sec:three} uses only the preliminary results of
Sections~\ref{sec:prelim} and~\ref{sec:primes}. Section~\ref{sec:classes}
returns to the question about conjugacy classes.

\section{Reduction to two polynomials}\label{sec:conjugacy}

Fix a nonscalar $g\in\SL_n(\Z)$, $n\geq4$. We seek $A\in\SL_n(\Z)$
such that $A$ and $B=Ag$ are conjugate in $\SL_n(\Z)$. As in
Section~\ref{sec:idea}, we require $A(ge_i)=e_{i+1}$ for $i\leq n-2$
and fix the last row of $A$ as below.

Given a monic polynomial $F$ of degree $n$ with constant term $(-1)^n$,
when can we arrange that $\chi_A=\chi_B=F$? Once we have done so,
how can we tell whether $A$ and $B$ are conjugate? The main result of
this section, Proposition~\ref{prop:criterion}, answers both questions.
For a fixed basis and last row, the answer to the second question
depends only on $F$. We choose the basis in Section~\ref{sec:basis}.

\subsection{The coordinates}
We may conjugate $g$ by any element of $\GL_n(\Z)$. A list of
integral vectors is \emph{primitive} if it extends to an integral basis,
or equivalently, if it is independent modulo every prime. We call
a matrix primitive if its columns form a primitive list.

Let $r$ be the largest positive integer modulo which $g$ is scalar.
It is the gcd of the off-diagonal entries and the differences of the
diagonal entries of $g$. Write
\begin{equation}\label{eq:level}
           g=\gamma I+rH,\qquad h=(r,\gamma-1),\qquad \tau=r/h,
\end{equation}
where $(a,b)$ denotes the positive gcd. Then $\gamma^n\equiv1\pmod r$
and $H$ is nonscalar modulo every prime.

Put $d=n-1$, $k=n-2$ and $\ep=(-1)^n$. We want $e_i$ and $ge_i$
in a common hyperplane for $i\leq k$. Suppose $f$ is an integral
row with $f,fH$ primitive. Put
\[
                \cV=\ker f,\qquad \cW=\ker f\cap\ker(fH).
\]
Thus $\cW$ consists of the vectors in $\cV$ which $g$ sends into
$\cV$. Choose a basis $e_1,\ldots,e_k$ of $\cW$, extend it to a
basis of $\cV$ by a vector $e_d$ with $fHe_d=1$, and take $e_n$
with $fe_n=1$. We call such a basis \emph{adapted}. In this basis
\[
              fg=(0,\ldots,0,r,\gamma_*),\qquad
              \gamma_*=\gamma+rH_{nn}.
\]
We identify $\cV$ with the polynomials of degree less than $d$ by sending
$e_i$ to $x^{i-1}$. When convenient we use the same notation for a
polynomial and its coefficient vector. Put
\[
       P=(e_1,\ldots,e_k),\qquad M=(e_2,\ldots,e_d),\qquad Q=gP.
\]
Our condition on the first $k$ columns of $B$ reads $AQ=M$.

For the two expansions along the last row we shall use
\[
       \det(xP-M,v)=v(x),\qquad Uv\coloneqq\det(xQ-M,v),
\]
where $v\in\cV$ is the last column. Regard $U$ as a $d$ by $d$
integral matrix and put $K=\det U$. The coefficients of $1$ and
$x^{d-1}$ in $Uv$ are $v_1$ and $\det(Q,v)$. We have
\begin{equation}\label{eq:U}
 UM=xUQ,\qquad U\equiv\diag(1,\gamma,\ldots,\gamma^{d-1})\pmod r.
\end{equation}
For the first identity repeat a column of $xQ-M$. For the second
use $Q\equiv\gamma P\pmod r$.

\begin{lemma}\label{lem:beta}
If $|K|$ is prime, there is a unit $\beta$ modulo $K$ such that,
for $v\in \cV$,
\[
                     v\in U\cV\quad\Longleftrightarrow\quad
                     v(\beta)\equiv0\pmod K .
\]
\end{lemma}

\begin{proof}
Modulo $K$ the kernel of $U$ is a line. It lies in the image of $Q$
by the formula for the coefficient of $x^{d-1}$, since $Q=gP$ has
full rank. By \eqref{eq:U} the map $Qz\mapsto Mz$ preserves this line
and acts on it by a nonzero scalar $\beta$. Thus $\beta Q-M$ has
dependent columns, so $(Uv)(\beta)=0$ modulo $K$ for every $v$.
Both lattices have index $|K|$.
\end{proof}

\subsection{Matching the characteristic polynomials}
The last row of $A$ will depend on one integer $S\neq0$ with
$S\gamma\equiv1\pmod r$. Put $T=(S\gamma_*-1)/r$. To complete $Q$
to a basis, set
\begin{equation}\label{eq:p-b}
           (p,e_n+b)=(ge_d,ge_n)\mat{\gamma_*&-T\\-r&S}.
\end{equation}
The matrix on the right has determinant one and takes $(r,\gamma_*)$
to $(0,1)$. Thus $p,b\in\cV$, $\det(Q,p)=1$ and $Up$ is monic of
degree $d-1$.

In the domain basis $(Q,p,e_n+b)$ choose the last row of $A$ to be
$(0,\ldots,0,1,0)$. The matrices of determinant one with this row
and $AQ=M$ are precisely those given by
\begin{equation}\label{eq:A}
                 AQ=M,\qquad Ap=y+e_n,\qquad A(e_n+b)=-\Delta,
\end{equation}
where $y\in\cV$, $\Delta=\delta+Mc$, $\delta=\ep e_1$ and $c\in\Z^k$.
Inverting \eqref{eq:p-b} gives
\[
       BP=M,\qquad Be_d=S(y+e_n)-r\Delta,\qquad
       Be_n=T(y+e_n)-\gamma_*\Delta .
\]
The last rows of $xI-A$ and $xI-B$ in the respective domain bases
end in $(-1,x)$ and $(-S,x-T)$. Expanding along these rows gives
\begin{equation}\label{eq:two-chi}
 \begin{aligned}
         \chi_A&=x^2Up+xU(b-y)+U\Delta,\\
         \chi_B&=x(x-T)e_d-x(Sy-r\Delta)+\Delta .
 \end{aligned}
\end{equation}

Assume henceforth in this section that $|K|$ is prime. Fix
$F=x^n+\sum_{i=1}^d f_i x^i+\ep\in\Z[x]$. Since $UM=xUQ$, the first
equation determines $y$ in terms of $c$,
\begin{equation}\label{eq:yF}
      \chi_A=F\quad\Longleftrightarrow\quad y=y_F+Qc,\qquad
      y_F=b+U^{-1}\left(xUp+\frac{U\delta-F}{x}\right).
\end{equation}
The expression in parentheses is a polynomial of degree less than $d$.
By Lemma~\ref{lem:beta}, $y_F$ is integral if and only if
$F(\beta)\equiv0\pmod K$.

How far can we now vary $\chi_B$? Put
\begin{equation}\label{eq:R}
       R=\frac{P+rM-SQ}{r},\qquad \lambda(v)=\det(R,v).
\end{equation}
The matrix $R$ is integral since $SQ\equiv P\pmod r$.
Substituting $y=y_F+Qc$ into \eqref{eq:two-chi} gives
\begin{equation}\label{eq:error}
       \chi_B=F-xZ_F+rxRc,\qquad
       Z_F=\frac{F-x^n-\ep}{x}+Te_d-r\delta+Sy_F .
\end{equation}
Thus we must solve $rRc=Z_F$. If $R$ is primitive, its columns
form a basis of $\ker\lambda$. Once $r$ divides $Z_F$ coefficientwise,
there remains just one equation
\begin{equation}\label{eq:obstruction}
                         \Psi(F)\coloneqq \lambda Z_F=0.
\end{equation}
We shall need the linear part of $\Psi$. By \eqref{eq:yF},
\begin{equation}\label{eq:L}
             \Psi(F+xv)-\Psi(F)=\cL v,\qquad
             \cL=\lambda(I-SU^{-1}).
\end{equation}

\subsection{Integral conjugacy}
We use the convention of Section~\ref{sec:idea} for the resultant.
In particular, for monic $F,q$ we have
$\Res(F,q)=(-1)^{\deg F\deg q}\Res(q,F)$.

\begin{proposition}\label{prop:criterion}
Assume $|K|$ is prime, $R$ is primitive and $(K,S,\beta-T)=1$.
Let $F\in\Z[x]$ be monic of degree $n$ with $F(0)=(-1)^n$.

\smallskip
\noindent\textup{(i)} There is a matrix $A$ of the form \eqref{eq:A}
with $\chi_A=\chi_{Ag}=F$ if and only if
\begin{align}
       &F(\beta)\equiv0\pmod K,\qquad F(T)\equiv0\pmod S,
                                                       \label{eq:tests}\\
       &F(\gamma x)\equiv F(x)\pmod r,\qquad \Psi(F)=0.
                                                       \label{eq:scalar}
\end{align}

\noindent\textup{(ii)} For any such $A$, the matrices $A$ and $Ag$
are conjugate in $\SL_n(\Z)$ if and only if there is a $q\in\Z[x]$
such that
\begin{align}
       &q(\beta)\equiv0\pmod K,\qquad q(T)\equiv0\pmod S,
                                                       \label{eq:qtests}\\
       &\Res(F,q)=KS.                                  \label{eq:res}
\end{align}
Thus each such pair $F,q$ gives $g$ as a commutator in $\SL_n(\Z)$.
\end{proposition}

\begin{proof}
\textup{(i)} We have seen that the conditions are
$F(\beta)\equiv0\pmod K$, $r\mid Z_F$ and $\Psi(F)=0$.
By \eqref{eq:error}, $r\mid Z_F$ means that $\chi_B\equiv F\pmod r$.
But $B\equiv\gamma A$ and $\gamma^n\equiv1\pmod r$, so
$\chi_B(\gamma x)\equiv F(x)\pmod r$. This gives \eqref{eq:scalar}.
In terms of the coefficients the congruence reads
$r\mid(1-\gamma^i)f_i$ for $1\leq i\leq d$. Finally $fB\equiv Tf\pmod S$
gives $F(T)\equiv0\pmod S$.

\smallskip
\noindent\textup{(ii)} Put $B=Ag$ and $\cR=\Z[x]/(F)$. To compare the two lattices,
consider the maps
\[
           T_D\colon\Z^n\longrightarrow\cR,\qquad
           T_D(v)=f\adj(xI-D)v\qquad(D=A,B).
\]
By the adjugate identity, $T_DD=xT_D$ in $\cR$. Replacing the last
column by $v$ in the determinant expansions of \eqref{eq:two-chi}
gives
\begin{equation}\label{eq:lattice}
 \begin{aligned}
 T_A|_{\cV}&=U,   & T_Ae_n&=xUp-Uy,\\
 T_B|_{\cV}&=SI, & T_Be_n&=xe_d-Sy+r\Delta.
 \end{aligned}
\end{equation}
In both cases the last polynomial is monic of degree $d$. Thus
$\det T_A=K$ and $\det T_B=S^d$.

Put $L_D=T_D\Z^n$. By \eqref{eq:tests}, the two evaluations
at $\beta$ modulo $K$ and at $T$ modulo $S$ are well defined on $\cR$.
Denote their kernels by $I=(K,x-\beta)$ and $J=(S,x-T)$, respectively.
We claim that
\begin{equation}\label{eq:ideals}
       L_A=I,\qquad
       \{q\in\cR\mid qL_B\subseteq S\cR\}=J .
\end{equation}
Indeed, Lemma~\ref{lem:beta} and \eqref{eq:lattice} give
$L_A\subseteq I$, and both have index $|K|$. Modulo $S$, the lattice
$L_B$ is generated by $T_Be_n$. Since $Be_n-Te_n\in\cV$, we have
$qT_Be_n\equiv q(T)T_Be_n\pmod S$. The leading coefficient of
$T_Be_n$ is one, proving the second equality.

In these coordinates any rational map intertwining $B$ and $A$
is multiplication by an element of $\Q[x]/(F)$. Since $S=T_Be_1$,
a map carrying $L_B$ into $I$ is multiplication by $q/S$ for some
$q\in I$. By \eqref{eq:ideals} we also need $q\in J$. Conversely,
$(K,S,\beta-T)=1$ gives $I+J=\cR$, so for $q\in I\cap J=IJ$ we have
$qL_B\subseteq SI$. Thus \eqref{eq:qtests} is precisely the condition
that $Y$ be integral. Since $T_AY=(q/S)T_B$, we have
\[
               \det Y=\frac{\det T_B}{\det T_A}
                        \frac{\Res(F,q)}{S^n}
                      =\frac{\Res(F,q)}{KS}.
\]
Thus $\det Y=1$ is equivalent to \eqref{eq:res}, and $AY=YAg$
gives $g=[A^{-1},Y^{-1}]$.
\end{proof}

\subsection{The remaining linear equation}
Suppose $F_0,q$ satisfy the congruences and the resultant identity
of Proposition~\ref{prop:criterion}, and let $s=\deg q<d$. Put
\begin{equation}\label{eq:variation}
                F=F_0+\tau xq\sum_{i=0}^{d-s-1} t_i x^i .
\end{equation}
By \eqref{eq:qtests} the congruences in \eqref{eq:tests} are preserved.
The resultant is unchanged since $F\equiv F_0\pmod q$, and the
coefficient congruences hold since $h\mid1-\gamma^i$ and $\tau h=r$.
By \eqref{eq:L}, dividing \eqref{eq:obstruction} by $rS$ gives
\begin{equation}\label{eq:linear}
              \frac{\Psi(F_0)}{rS}
                  +\sum_{i=0}^{d-s-1}\frac{\cL(x^iq)}{hS}\,t_i=0.
\end{equation}

This equation has integral coefficients. Indeed $r\mid Z_F$ for every
$F$ in \eqref{eq:variation}. Modulo $S$ we have $R\equiv M+P/r$, whence
\begin{equation}\label{eq:evalS}
             \lambda(v)\equiv(-1)^k v(T)\pmod S,\qquad
             T\equiv-1/r\pmod S.
\end{equation}
By \eqref{eq:error},
$T Z_F(T)\equiv F(T)-\ep(1+rT)\equiv0\pmod S$.
Thus $rS\mid\Psi(F)$, since $(r,S)=1$ and $T$ is a unit modulo $S$.
Taking differences proves the assertion for the coefficients of the
$t_i$. By B\'ezout's identity, \eqref{eq:linear} has an integral
solution if and only if it has a solution over $\Z_\ell$ for every
prime $\ell$.

\section{Reductions and primitive pairs}\label{sec:prelim}

We treat two cases directly. For the remaining matrices we choose
the row $f$ of Section~\ref{sec:conjugacy} and remove from $r$ the
prime powers modulo which $g$ is the identity.

\subsection{Large eigenspaces}
For Section~\ref{sec:three} we keep track of the second factor in
odd dimension, where any basis can be oriented by negating it.

\begin{lemma}\label{lem:rankone}
Let $n\geq3$. If some eigenspace of $g\in\SL_n(\Z)$ over $\C$ has
codimension at most one, then $g$ is a commutator in $\SL_n(\Z)$.
For odd $n$ the second factor can be taken conjugate to the
permutation matrix of an $n$-cycle.
\end{lemma}

\begin{proof}
The eigenvalue is rational since each conjugate has the same
multiplicity. Thus it is $\delta=\pm1$.
Write $g=\delta I+uv$ with $u$ a primitive integral column and $v$
an integral row, possibly zero. Then
$\delta^{n-1}(\delta+vu)=1$.

Suppose first that $vu=0$. Taking $u$ as the first basis vector
and applying the Euclidean algorithm on the quotient, we obtain
$g=\delta I+cE_{1n}$. For $\delta=1$ and $n$ even the elementary
matrix identity in the introduction suffices. For odd $n$ we have
$\delta=1$. Let $P$ be the cycle $Pe_i=e_{i+1}$, with indices taken
modulo $n$, and put $b=\sum_i e_i$, $z=(e_1-e_2)^t$. Then
$[I+cbz,P]=I+cb(z-zP^{-1})$. The row $z-zP^{-1}=(e_1-2e_2+e_3)^t$ is primitive and annihilates
$b$, so the same change of basis gives the result.

If $vu=0$ and $\delta=-1$, write $n=4+2m$. The matrices
\[
 D=\sm{1&0\\0&-1},\qquad H=\sm{0&1\\1&0},\qquad J=\sm{0&-1\\1&0}
\]
anticommute in pairs. Form block diagonal matrices $X,Y$ by taking
the pairs of blocks $(H,D)$, $(D,B)$ and $m$ copies of $(J,D)$,
where $B=H$ for $m$ even and $B=J$ for $m$ odd. Both determinants
are one and $[X,Y]=-I$. Now
\[
 [X,(I+cE_{13})Y]=-(I+cE_{23})(I-cE_{13})
                 =-I+c(e_1-e_2)e_3^t,
\]
which is conjugate to $g$.

If $vu\neq0$, then $n$ is odd, $\delta=-1$ and $vu=2$. Taking $u$
first, we can reduce the remaining entries of $v$ modulo two and
apply elementary operations to obtain
\[
          g=G+cE_{12},\qquad G=\diag(1,-1,\ldots,-1),\quad c=0,1.
\]
With $D_0=\diag(1,-1,1,-1,\ldots,1)$ we have $G=[D_0,P]$.
For $c=1$ use the same commutator on the lattice $\Z^n+\Z b/2$,
which both factors preserve. In its basis $e_1,b/2,e_3,\ldots,e_n$
the matrix of $G$ is $G+E_{12}$. The map $I+P$ commutes with $P$
and carries this lattice onto $\Z^n$, since $(I+P)b/2=b$ and
$\det(I+P)=2$. Thus the second factor is still conjugate to $P$.
We may negate $D_0$ if necessary.
\end{proof}

\begin{lemma}\label{lem:squarezero}
If $g\in\SL_4(\Z)$ satisfies $(g-\delta I)^2=0$ for $\delta=\pm1$,
then $g$ is a commutator in $\SL_4(\Z)$.
\end{lemma}

\begin{proof}
A rational plane between the image and the kernel of $g-\delta I$
meets $\Z^4$ in a direct summand. Thus in a suitable basis
$g=\sm{\delta I&N\\0&\delta I}$.
For $\delta=1$ take $C=\sm{0&-1\\1&1}$. Since $\det(C-I)=1$, we have
\[
                g=\left[\mat{C&0\\0&I},\mat{I&(C-I)^{-1}N\\0&I}\right].
\]
For $\delta=-1$ use Smith normal form to put $N=\diag(a,b)$,
then add the second column to the first and subtract the first row
from the second. These operations amount to independent changes of
basis in the two blocks. Now $N=\sm{a&0\\b-a&b}$ and, with $H,D$
as in Lemma~\ref{lem:rankone} and $E_{ij}$ of size two,
\[
               g=\left[\mat{H&bE_{22}\\0&D},\mat{D&aE_{12}\\0&H}\right].
               \qedhere
\]
\end{proof}

\subsection{Choosing a primitive pair}
To make $f,fH$ primitive we must keep their minors from vanishing
simultaneously modulo any prime. The following lemma reduces this
to finitely many congruences by restricting the minors to a line.

\begin{lemma}\label{lem:avoid}
Let $P_1,\ldots,P_m\in\Z[X_1,\ldots,X_a]$ have no common nonconstant
factor over $\C$. Suppose that for every prime $p$ they do not all
vanish at some point of $\F_p^a$. Then there exists $u\in\Z^a$ with
$(P_1(u),\ldots,P_m(u))=1$.
At finitely many primes we may fix the residue of $u$ modulo a
prime power, subject to the same nonvanishing condition modulo the
prime. We may also take $u$ in any given nonempty Zariski open set
over $\C$ and arbitrarily far out in any nonempty open cone in $\mathbb R^a$.
\end{lemma}

\begin{proof}
Choose $u_0\in\Z^a$ satisfying the congruences and the Zariski open
condition, with some $P_i(u_0)\neq0$. This is possible since every
full residue class is Zariski dense.

For a tuple of indeterminates $Y$ the polynomials $P_i(u_0+tY)$
are relatively prime in $\Q(Y)[t]$. Indeed, a common irreducible
factor of positive $t$-degree in $\Q[Y,t]$ cannot be $t$, and after
inverting $t$ the substitution $X=u_0+tY$ is invertible. Clearing
denominators in a B\'ezout identity gives a nonzero $D(Y)\in\Z[Y]$
in the ideal $(P_1(u_0+tY),\ldots,P_m(u_0+tY))$ of $\Z[Y,t]$.

At the finitely many primes dividing every $P_i(u_0)$, choose $y$
modulo the prime so that some $P_i(u_0+y)$ is nonzero there.
We may take $y$ integral in the cone with $D(y)\ne0$, since the
cone contains arbitrarily large balls and hence meets each full
residue class in a Zariski dense set.
On the line $u_0+ty$ only primes dividing $D(y)$ can divide all
the values. At each of these primes either $t=0$ or $t=1$ works.
Combine the choices by the Chinese remainder theorem, taking $t=0$
modulo the prime powers fixed at the outset. All sufficiently large
positive $t$ in the resulting progression meet both open conditions.
\end{proof}

The proof also allows us to omit finitely many primes from the gcd
condition and fix arbitrary residue classes there.

Write $\nu_p$ for the $p$-adic valuation. To any fixed $p$-adic
precision, a rational function is locally constant wherever it is defined.

\begin{corollary}\label{cor:pair}
Let $H$ be as in \eqref{eq:level}. Outside the case of
Lemma~\ref{lem:rankone} there is an integral row $f$ such that $f,fH$
are primitive, subject to any compatible congruences at finitely many
primes. If the minimal polynomial of $H$ has degree at least three,
we may also require $f,fH,fH^2$ to be independent over $\Q$.
The analogous assertions hold for columns.
\end{corollary}

\begin{proof}
The common zero set of the two by two minors of the matrix with
rows $f,fH$ is the union of the left eigenspaces of $H$. Each has
codimension at least two, so the minors have no common factor.
Since $H$ is nonscalar modulo every prime, Lemma~\ref{lem:avoid}
applies. The additional independence is a nonempty open condition
by rational canonical form.
\end{proof}

\subsection{Changing the lattice}
If $p^a$ is the exact power of $p$ dividing $r$ and
$g\equiv I\pmod{p^a}$, we can remove $p^a$ from the scalar modulus
by passing to a sublattice. What matters is that the two factors
constructed there preserve the original lattice.

\begin{lemma}\label{lem:identity}
To prove Theorem~\ref{thm:main} for $n\geq4$ outside the cases of
Lemmas~\ref{lem:rankone} and~\ref{lem:squarezero}, it suffices to
construct $A,Y$ by Proposition~\ref{prop:criterion} when
every prime dividing $r$ divides $\tau$.
\end{lemma}

\begin{proof}
Write $g_0,r_0$ for the original matrix and its scalar modulus.
Let $\eta$ be the product of the prime powers $p^a\parallel r_0$
for which $g_0\equiv I\pmod{p^a}$. We may assume $\eta>1$.
Choose adapted coordinates for $g_0$ by Corollary~\ref{cor:pair}
and put
\[
 J=\diag(I_d,\eta),\qquad g=J^{-1}g_0J,\qquad r=r_0/\eta.
\]
The matrix $g$ is integral. Since $(r,\eta)=1$, it is congruent
to the same scalar as $g_0$ modulo $r$. Its last row has penultimate
entry $r$, so its scalar modulus is exactly $r$. Thus every prime
dividing $r$ divides $\tau$. Moreover
\[
                    g\equiv I+ruw\pmod\eta,\qquad
                    u=e_n,\quad w=e_d^t.
\]
The eigenspaces have the same dimensions and the minimal polynomial
is unchanged.

Apply the construction of Section~\ref{sec:conjugacy} to $g$ in
any new adapted basis, transforming $u,w$ accordingly. Work modulo
$\eta$. Since $r$ is a unit, $fH$ is a multiple of $f$ plus
$(fu)w$. Evaluation on $e_d$ gives $(fu)we_d=1$, and evaluation
on $P$ then gives $wP=0$. Thus $Q=P$, and \eqref{eq:A} gives
$Ae_i=e_{i+1}$ for $i<d$ and $fAe_d=1$ since $\det(Q,p)=1$.

As $B=Ag=A+rAuw$, the equality $\chi_B=\chi_A$ gives
$w\adj(xI-A)Au=0$. Expanding $w(xI-A)^{-1}Au$ at infinity gives
$wA^ju=0$ for all $j\geq1$, and $wu=0$ as well. The common kernel
of $w,wA,\ldots,wA^{d-1}$ is exactly the line spanned by $u$. Indeed,
on $\cV$ their matrix is antitriangular with $we_d$ on the
antidiagonal, and $fu$ is a unit. Thus $Au=Bu=tu$ for some $t$.

Now $AY=YB$ gives $AYu=tYu$. Subtract a multiple of $u$ from $Yu$
to obtain $v\in\cV$ with $Av=tv$. The last coordinate gives $v_d=0$,
and the shift gives $v=0$. Thus $A$ and $Y$ preserve the line spanned
by $u$. In the original adapted basis this says exactly that
$JAJ^{-1}$ and $JYJ^{-1}$ are integral.
\end{proof}

We make this reduction throughout for $n\geq4$. In particular,
$2\mid r$ implies $4\mid r$, since a scalar unit modulo two is one.

\section{Choosing the basis}\label{sec:basis}

We choose the basis before fixing $S$. Thus the rows $\lambda$ and
$\cL$ in \eqref{eq:R} and \eqref{eq:L} are polynomials in $S$.
Write $\lambda_i,\cL_i$ for their entries, indexed from one, and
$\lambda_*$ for their common value at $S=0$. Since $R=M+P/r$ at
$S=0$, we have $\lambda_*v=(-1)^k v(-1/r)$.

For $n\geq5$ the first two coefficients in
\eqref{eq:linear} are proportional to $\cL(q)$ and $\cL(xq)$.
The dependence of this pair on the constant and linear terms of
$q$ is given by the matrix
\[
                   \mat{\cL_1&\cL_2\\\cL_2&\cL_3}.
\]
We need its determinant to be a nonzero polynomial in $S$. The
same determinant occurs for $n=4$.

\begin{proposition}\label{prop:basis}
Let $n\geq4$ and suppose we are outside the cases of
Lemmas~\ref{lem:rankone} and~\ref{lem:squarezero}. Fix local bases
as in Section~\ref{sec:conjugacy} at the primes dividing $r$, all with
the same determinant $1$ or $-1$. If $r=1$ the orientation is free.
We can approximate these bases to any given finite precision by an
integral adapted basis with the following properties.
\begin{enumerate}
\item[$(i)$] $|K|$ is an arbitrarily large prime and $\lambda_*$
does not vanish on $\ker U$ modulo $K$.
\item[$(ii)$] The entries of $\cL$ have no common zero in $\C$ and
$\cL_1\cL_3-\cL_2^2$ is not identically zero.
\item[$(iii)$] For $n=4$, $\cL_1,\cL_2$ have no common complex zero,
$\beta\neq-1/r$ modulo $K$, and $\lambda_*\adj(U)e_1$ is a nonzero
square modulo $K$.
\end{enumerate}
\end{proposition}

We first arrange the open conditions over $\C$. Varying one basis
vector will then make $K$ run through an arithmetic progression.
The difficulty is to make this progression reduced.

\subsection{The open conditions}
Fix $f$. The changes of adapted basis on $\cV$ of determinant one are
\begin{equation}\label{eq:group}
              D=\mat{G&u\\0&1},\qquad G\in\SL_k,\qquad
              Q\longmapsto D^{-1}QG .
\end{equation}
The coefficient of $S^k$ in $\lambda$ is $(-1/r)^k$ times the last row
of $U$. Thus for $K\neq0$ the last entry of $\cL$ has degree $k+1$
and its other entries have degree at most $k$. The conditions in
$(ii)$ are Zariski open. Indeed, after homogenizing to degree $k+1$
there is no common root at infinity. The absence of a common root can
be tested by the resultant of two generic linear combinations of the
entries. For the first two entries when $k=2$ we impose the same
condition after homogenizing to degree two.

Suppose first that $Q=PT$ for a nonscalar $T\in\GL_k(\C)$.
By openness it suffices to work in the closure of its conjugacy
class. In Jordan form, diagonal conjugation lets us send any unwanted
superdiagonal entries to zero. Thus we may assume that $T$ is the
direct sum of a nonscalar two by two block and diagonal entries
$t_3,\ldots,t_k$. Conjugate the first block, of trace $\sigma$ and
determinant $\delta$, to the form
\[
          \mat{a&b\\c&\sigma-a},\qquad
          c=\frac{a(\sigma-a)-\delta}{b},
\]
with $a,b$ generic. These conjugations can be taken of determinant
one over $\C$. Expanding the determinants gives
\[
 \begin{aligned}
     Ue_1&=1-cx,\qquad Ue_2=ax,\\
     Ue_i&=t_3\cdots t_{i-1}(bx^{i-2}+\delta x^{i-1})\qquad (i\geq3).
 \end{aligned}
\]
In particular $K\neq0$. For this calculation, multiply both $\lambda$
and $\cL$ by $(-1)^k r$. Then
\[
 \begin{aligned}
 \lambda_1&=r-Sc,\qquad \lambda_2=Sa-1,\qquad
 \lambda_3=(\delta S^2-\sigma S+1)/r+bS,\\
 \lambda_{i+1}&=(St_i-1)\lambda_i/r\qquad (3\leq i\leq k).
 \end{aligned}
\]
The first two entries of $\cL U$ are
\[
           (1-S)(r-Sc)-c(Sa-1),\qquad (a-S)(Sa-1).
\]
For generic $a,b$ the first does not vanish at $a$ or $1/a$.
Since $U$ preserves the first coordinate plane, $\cL_1,\cL_2$ have
no common root and $\cL_2$ has degree two.
For fixed $S\neq0,1$, let $b$ tend to infinity. Solving $\mu U=\lambda$
gives $\mu_2=S-1/a$, $\mu_1=\lambda_1+c\mu_2$ and
$\delta\mu_3=\lambda_3-b\mu_2$. Hence
\[
 \cL_1\longrightarrow r(1-S),\qquad \cL_2=O(1),\qquad
 \cL_3=Sb\left(1-\frac1{a\delta}\right)+O(1).
\]
This proves the assertion about the minor.

To reduce to this case, fix an eigenvector $v$ of $g$ and take a
generic complex row $f$ annihilating it. The induced action on
$\C^n/\C v$ is nonscalar by our eigenspace assumption, so $f,fH$
are independent. Also $f$ does not vanish identically on any
$k$-dimensional eigenspace, since $k\geq2$. Thus $v\in\cW$ and
$Q$ is not proportional to $P$. Write $Q=\binom{T}{\theta}$ with last
row $\theta$. If $\theta=0$ we are done. Otherwise, by translating $e_d$
we can add an arbitrary column times $\theta$ to $T$. We can therefore
make $T$ invertible and its trace different from $k$ times the
eigenvalue of $v$. Indeed $T$ is injective on $\ker\theta$, and the
trace varies nontrivially. With $v$ first, take
$G=\diag(t^{1-k},t,\ldots,t)$ in \eqref{eq:group} and $u=0$. As
$t\to0$ both the bottom row and the upper right block tend to zero.
The limiting top block retains the trace and determinant
of $T$ and the eigenvalue of $v$, so it is invertible and nonscalar.

Thus for generic $f$ the conditions hold on a nonempty open set
of completions. Indeed, on a chart where a fixed minor of $f,fH$
is nonzero we can complete the pair with the required determinant
by rational functions of $f$. Nonvanishing at one choice of $f,G,u$
then persists on an open set. As in the proof of Corollary~\ref{cor:pair},
choose such an integral $f$ satisfying the local congruences, with $f,fH,fH^2$
independent over $\Q$ whenever the minimal polynomial has degree at
least three. Complete the primitive pair. We can match the local bases
since the changes on $\cV$ are given by \eqref{eq:group} and elementary
matrices over residue rings lift simultaneously by the Chinese remainder
theorem. The choices of $e_n$ lift in the same way in the affine lattice $fe_n=1$.

\subsection{Varying the last vector of the hyperplane}
Separate the first row of $Q$ by writing
\[
                 Q=\binom{v}{T_0},\qquad
                 \mathcal O=\mat{v\\vT_0\\\vdots\\vT_0^{k-1}} .
\]
The last row of $T_0$ is still denoted by $\theta$. We claim
$K=\det\mathcal O$. Indeed,
\[
      Ue_1=\det(I-xT_0),\qquad UM=xv\adj(I-xT_0).
\]
The second equality follows from $UM=xUQ$. Expanding
$(I-xT_0)^{-1}$ at zero shows that $U$ is the product of a
lower unitriangular matrix and $\diag(1,\mathcal O)$.

Suppose $\theta\neq0$. Let $\alpha$ be the column of cofactors of
the last row of $\mathcal O$, so $UM\alpha=Kx^k$. Put $m=\alpha_k$
and $\eta=\theta\alpha$. We will arrange
\begin{equation}\label{eq:coprime}
             (K,m)=1,\qquad m\eta\,\lambda_*M\alpha\neq0.
\end{equation}
Then $(K,\eta)=1$ as well. Indeed, modulo any prime dividing $K$
the first $k-1$ rows of $\mathcal O$ are independent and $\alpha$
spans its kernel. By Cayley--Hamilton the kernel is $T_0$-invariant.
Since $Q$ is injective and $v\alpha=0$, $T_0\alpha$ is a nonzero
multiple of $\alpha$. Its last entry $\eta$ is therefore nonzero.

Take the cofactors of the last row in the leading $(k-1)$ by $(k-1)$
minor of $\mathcal O$, and append a zero to obtain a column $w$. Thus
\[
 w_k=0,\qquad vT_0^iw=0\quad(0\leq i<k-2),\qquad vT_0^{k-2}w=m .
\]
Adding $tMw$ to $e_d$ replaces $T_0$ by $T_0-tw\theta$ and keeps
$v,\theta$ fixed. Hence only the last row of $\mathcal O$ changes,
by $-tm\theta$. Thus $\alpha$ stays fixed and
\begin{equation}\label{eq:prime-index}
                            K_t=K-tm\eta.
\end{equation}
Since $(K,r)=1$ by \eqref{eq:U}, this progression remains reduced
when we restrict $t$ to multiples of any fixed power of $r$. We can
therefore retain the local congruences and use Dirichlet's theorem
to make $|K_t|$ an arbitrarily large prime. The open conditions
exclude only finitely many $t$. In the new basis, modulo this prime,
\begin{equation}\label{eq:cofactor}
       \ker U=\langle M\alpha\rangle,\qquad
       \beta=m/\eta,\qquad \beta^k\adj(U)e_1=\adj(U)e_d=M\alpha.
\end{equation}
Indeed the new $T_0$ satisfies $T_0\alpha=(\eta/m)\alpha$, so
$\beta Q\alpha=M\alpha$. The last identities follow from
$UM\alpha=K_te_d$ over $\Z$, since evaluation at $\beta$ spans
the left kernel of $U$ modulo $K_t$.

\subsection{Coprimality of the progression}
We apply Lemma~\ref{lem:avoid} to $K,m$ as functions of the change
of basis \eqref{eq:group}. We check the local condition first.

Over any field, for any injective $Q$, we can make $U$ invertible.
We argue by induction on $k$, the empty list being immediate.
Make the bottom row of $Q$ equal to $(0,\ldots,0,c)$ by a change
$G$. Its first $k-1$ columns in the first $k$ rows give the same
problem one size smaller. Make the corresponding $U'$ invertible,
using changes on the first $k$ coordinates that preserve the bottom
row of $Q$. If the last column is $\binom{w'}{c}$, expansion gives
\begin{equation}\label{eq:smaller}
                  U\binom{y}{z}=(1-cx)U'y+zxU'w'.
\end{equation}
For $c=0$, the last term for $z=1$ has degree $k$ by injectivity.
For $c\neq0$ translate $e_d$ so that $U'w'=1$ and evaluate at $1/c$.

Over $\C$, since $\theta\neq0$ we can also take $c\neq0$ and $w'=0$.
Then $\ker U$ is the last coordinate line. Thus $\mathcal O$ has
rank $k-1$ and its first $k-1$ rows are independent, being successive
iterates of $v$. Hence $M\alpha$ spans this line, so $m\neq0$,
$\eta=cm\neq0$ and $\lambda_*M\alpha=m/r^k\neq0$.
This proves that the open condition in \eqref{eq:coprime} is nonempty.

We next show that the locus $K=m=0$ in the group \eqref{eq:group}
has codimension at least two. This group is irreducible of dimension
$k^2-1+k=dk-1$. When $K=0$, the kernel of $U$ is stable under
$D^{-1}QGz\mapsto Mz$ as in the proof of Lemma~\ref{lem:beta}.
Taking an eigenvector over $\C$ gives
\begin{equation}\label{eq:incidence}
            QGz=tDMz,\qquad z\in\mathbf P^{k-1},\qquad t\neq0 .
\end{equation}
Here $Q$ denotes the matrix before the change of coordinates.

If $z_k\neq0$, normalize $z_k=1$. The last coordinate of
\eqref{eq:incidence} determines $t$ and the others determine $u$.
The $dk-2$ parameters $G,z$ satisfy the extra equation $m=0$.
It is nontrivial by the preceding choice $w'=0$ with $z=e_k$.
If $z_k=0$, write $Mz=Pz'$ with $z,z'$ independent. Then
$Gz\in\ker\theta$, and $Gz,t$ determine $Gz'$. Counting $z,Gz,t$,
the remaining $k-2$ columns of $G$ in this basis and $u$, subject
to $\det G=1$, gives at most
\[
                (k-2)+(k-1)+1+k(k-2)-1+k=dk-3
\]
parameters. For $k=2$ the determinant condition fixes $t$ itself.

To apply Lemma~\ref{lem:avoid} on affine space, let $\phi$ be a
polynomial parametrization of \eqref{eq:group} which is onto over
every field. Use independent translations and a sufficiently long
product of elementary matrices with independent entries, cycling
through all positions. Elimination over any field takes a bounded
number of steps for fixed $k$.

Take $D=\phi(X)\phi(Y)$ with two independent sets of variables.
The pullbacks of $K,m$ have no common nonconstant factor. Indeed,
if such a factor depends on $X_1$, fix the other $X$ variables
generically. For generic $Y$ we can then choose $X_1$ over $\C$ so
that the factor vanishes. Thus a dense set of $\phi(Y)$ lies in the
union of the left translates of $\{K=m=0\}$ by $\phi(X)^{-1}$ as
$X_1$ varies. This union has dimension at most $dk-2$, a contradiction.
For a factor depending on a $Y$ variable use right translates.
Lemma~\ref{lem:avoid} now gives \eqref{eq:coprime} together with all
the open conditions. The local choices at the primes dividing $r$ are
admissible by \eqref{eq:U}.

\subsection{An invariant subspace}
Suppose $\theta=0$, so $Q=PC_0$ for $C_0\in\GL_k(\Z)$. By our choice
of $f$ the minimal polynomial of $g$ is quadratic. Indeed invariance of
$\cW$ implies $fH^2\in\langle f,fH\rangle$. Moreover $C_0$ is nonscalar.
Otherwise, writing the minimal polynomial as $(x-a)(x-b)$ with
$g|_{\cW}=aI$, the eigenspace for $a$ is exactly $\cW_\Q$ by hypothesis.
Then $(g-bI)\Q^n\subseteq \cW_\Q$, contradicting the independence of
$f,fg$.

If $k\geq3$, choose a completion in which $C_0$ does not preserve
the first $k-1$ coordinates. This is one more nonempty open condition.
Restricting the parameters above to the required residue classes
still leaves a Zariski dense set, so we can meet all the open conditions.
Now fix the last coordinate row on $\cW$ and apply the preceding
argument to the first $k-1$ columns of $C_0$, whose bottom row is
nonzero. A change of basis $D'$ on $\cW$ acts on $\cV$ by
$\diag(D',1)$. Taking $c=0$ in \eqref{eq:smaller} gives
$K=\det(C_0)\det U'$.
The kernel of $U'$ embeds in that of $U$, and $\lambda_*$ restricts
to minus the corresponding row one size smaller. This proves $(i)$ and $(ii)$
when $k\geq3$.

\subsection{The sign in dimension four}
For $k=2$ write
\[
 Q=\mat{a&b\\c&d'\\e&z},\qquad D_0=ad'-bc,\qquad D_1=az-be .
\]
Then
\begin{equation}\label{eq:Ufour}
 U=\mat{1&0&0\\-c-z&a&b\\cz-d'e&-D_1&D_0},\qquad
 K=aD_0+bD_1,\qquad \lambda_*=(1,-1/r,1/r^2).
\end{equation}
Call $w$ a signed prime if $|w|$ is prime. For any negative rational
$l$, every reduced progression contains signed primes $w$ of arbitrarily
large absolute value with $l$ a square modulo $|w|$.
Indeed, by quadratic reciprocity the character $p\mapsto\leg{l}{p}$
is odd. Refine the progression to fix the class modulo eight and
the odd primes dividing the numerator or denominator of $l$, then
apply Dirichlet's theorem to the sign giving character one.

Suppose first that $(e,z)\neq(0,0)$. In \eqref{eq:coprime} we have
$\alpha=(-b,a)^t$, $m=a$ and $\eta=D_1$. Require also $e(e+rz)\neq0$,
a nonempty open condition on the basis of the plane. Before choosing
the prime, add multiples of $D_1e_1$ to $e_3$ to make $a+rb<0$
and $ra+D_1\neq0$.
Indeed $D_1$ stays fixed, while $(a,b)$ changes by multiples of
$D_1(e,z)$. Coprimality of $K,a$ persists. Any prime dividing both
would divide $bD_1$ and $a$, hence $D_1=az-be$, whereas $a$ is
unchanged modulo $D_1$. We can keep both the open conditions and the
congruences. In \eqref{eq:prime-index} choose $K$ a signed prime with
$|K|$ large and $(a+rb)/r^2$ a square modulo $K$. The last move
fixes $a,b,D_1$. By \eqref{eq:cofactor},
\[
       \beta=a/D_1,\qquad
       \beta^2\lambda_*\adj(U)e_1=(a+rb)/r^2\pmod K.
\]

Finally suppose $e=z=0$. Then $D_0=\pm1$. We arrange $D_0c/r>0$,
where $c/r$ is the oriented area of $e_1,He_1$ in $\cW$. For $r=1$
we can choose the orientation. Otherwise $r\geq3$ by
Lemma~\ref{lem:identity}. The discriminant of the plane restriction
of $g$ is divisible by $r^2$, is at least $-4$ and is nonzero by
Lemma~\ref{lem:squarezero}. It is therefore positive. The area form
is then indefinite, so either orientation works.

When the first coordinate of $e_1$ is nonzero, we can complete
$e_1$ rationally with one free parameter in the second column.
Thus for $e_1$ in a nonempty Zariski open set the open conditions
hold for all but finitely many completions. In $D_0c/r>0$ choose
an open cone on whose unit vectors $|c|$ is bounded away from zero.
Applying Lemma~\ref{lem:avoid} to the two coordinates of $e_1$,
we can take $e_1$ primitive in this cone and this Zariski open set
with $|c|>r$, retaining the congruences.
Complete the basis and add multiples of $e_1$ to $e_2$. This varies
$a$ by multiples of $c$, where $(a,c)=1$ and $(a,r)=1$. We can
choose $K=aD_0$ a large signed prime making $-D_0c/r$ a square, still
retaining the local and open conditions. By \eqref{eq:Ufour},
\[
          \beta=1/c,\qquad \lambda_*\adj(U)e_1=-D_0c/r\pmod K.
\]
Since $|c|>r$, we have $\beta\neq-1/r$ for large $|K|$.
This proves Proposition~\ref{prop:basis}.\qed

\section{An arithmetic lemma for the construction}\label{sec:primes}

We now turn to the construction of the polynomials. For the matrices
left after Section~\ref{sec:prelim}, we must choose the basis and
$S$ so that Proposition~\ref{prop:criterion} applies, and find $F,q$
satisfying its congruences and the two equations
\[
                   \Res(F,q)=KS,\qquad \Psi(F)=0.
\]
The choice of basis will depend on the local conditions at the primes
dividing $r$. This is why we allowed local choices in
Proposition~\ref{prop:basis}.

The same arithmetic problem arises in all dimensions, including
three. We must solve $ub^j\equiv1\pmod p$ with $j\equiv j_0\pmod M$,
where $M$ is even. As $j$ varies, $ub^j$ runs through the coset of
$\langle b^M\rangle$ containing $ub^{j_0}$. If $b^M$ generates the
squares, it suffices to make $ub^{j_0}$ a square. The point is that
we can prepare several choices of $b$ before choosing $p$.

\begin{lemma}\label{lem:order}
There is an absolute integer $N$ with the following property.
Let $b_1,\ldots,b_N\in\Q^\times$ be multiplicatively independent
and let $M_1,\ldots,M_N$ be positive even integers. Fix a reduced
progression $a\bmod m$ with $4\mid m$, $a\equiv3\pmod4$ and
$a\not\equiv1\pmod\ell$ for every odd prime $\ell\mid m$.
For arbitrarily large primes $p$ in this progression, some
$b_i^{M_i}$ generates the group of squares in $\F_p^\times$.
\end{lemma}

\begin{proof}
Fix $0<\theta<1/6$. We first show that for $\gg_m X/(\log X)^2$
primes $p\leq X$ in the progression, every odd prime factor of $p-1$
exceeds $X^\theta$. For such a $p$ there are few prime factors to
consider. We will show that each rules out only a bounded number of
the $b_i$.

Apply the lower bound linear sieve
\cite[Corollary~5.1]{HeathBrown2002} to the integers $p-1$ for
primes $p\leq X$ in our progression. We sieve by primes $\ell\nmid m$,
since no odd prime dividing $m$ divides $p-1$. For squarefree $d$
prime to $m$ write
\[
  \#\{p\leq X:p\equiv a\pmod m,\ d\mid p-1\}
       =\frac{\pi(X)}{\varphi(m)\varphi(d)}+E_d.
\]
The left side counts primes in one reduced class modulo $md$.
For $Q=X^{1/3}$ and large $X$, all the moduli $md$ with $d\leq Q$
are at most $X^{2/5}$. Thus the Bombieri--Vinogradov theorem
\cite[p.~2, (1)--(2)]{Thorner2014} gives
$\sum_{d\leq Q}|E_d|\ll_m X/(\log X)^3$, with the sum restricted
to these $d$. By Mertens' theorem the sum of $\log\ell/(\ell-1)$
over primes $w\leq\ell<z$ with $\ell\nmid m$ is at most
$\log(z/w)+O(1)$, as required by the sieve, and
\[
    \prod_{\substack{\ell<z\\\ell\nmid m}}
       \left(1-\frac1{\ell-1}\right)
        =\frac{c_m}{\log z}\left(1+O_m(1/\log z)\right),\qquad c_m>0.
\]
At $z=X^\theta$ the lower sieve function is positive since
$\log Q/\log z>2$. The main term is therefore $\gg_m X/(\log X)^2$,
as claimed.

Fix integers $t>1/\theta$ and $N>t/\theta$. We use the argument
of Gupta and Murty \cite{GuptaMurty1984}
(see also \cite[Lemma~12]{HazraMurtySivaraman2024}).
Choose any $t$ of the $b_i$. If they are all $\ell$th powers
modulo $p$ for some prime $\ell>X^\theta$ dividing $p-1$, they
generate a group of order at most $X^{1-\theta}$. Put
$D=\lceil X^{(1-\theta)/t}\rceil$. Two distinct exponent vectors
in $[0,D]^t$ therefore give the same product modulo $p$.

There are $O(D^t)$ nonzero differences of exponent vectors.
For each, the corresponding product of the $t$ rationals differs
from one by a nonzero rational number whose numerator has logarithmic
size $O(D)$. The prime $p$ divides one of these numerators. Thus
the number of exceptional primes, summed over the choices of $t$ indices,
is $O(D^{t+1})=o(X/(\log X)^2)$ since $(1-\theta)(1+1/t)<1$.

Choose a large prime $p$ counted by the sieve outside this exceptional
set. For each of the at most $1/\theta$ odd primes $\ell\mid p-1$,
fewer than $t$ of the $b_i$ are $\ell$th powers. Thus some $b_i$
has order divisible by the entire odd part of $p-1$. This is
$(p-1)/2$, since $p\equiv3\pmod4$. For large $X$ it is prime to
$M_i$, and $M_i$ is even, so $b_i^{M_i}$ generates the squares.
\end{proof}

In the construction a second prime $P$ will divide a denominator.
Clearing it will force the residue of $p$ modulo $P$. We use this
same congruence to arrange the square condition.

\begin{corollary}\label{cor:power}
Let $b,c,C\in\Q^\times$ with $c<0$, and let $s$ be a positive integer.
Fix a progression for $p$ as in Lemma~\ref{lem:order} and a reduced
progression for a signed prime $w=\sigma P$, where $P>0$.
Assume both progressions fix the residue modulo eight. Assume also
that the residue of $p$ is fixed modulo each odd prime dividing
the numerator or denominator of $b$, and likewise for $w$ and $c$.
One can choose $\sigma$ so that whenever $p,\sigma P$ lie in
these progressions and $p,P$ are sufficiently large primes,
\[
                     p\equiv c\pmod P
             \quad\Longrightarrow\quad \leg{bw}{p}=1 .
\]
Choose $N$ distinct sufficiently large such $P_i$, with $N$ as in
Lemma~\ref{lem:order}. Put $W_i=b\sigma P_i$, $d_i=W_i^s/C$.
For each $i$ fix a positive even integer $M_i$ and an integer $j_i$
such that $d_i^{j_i}$ is a square in $\Q$. Require $p\equiv c\pmod{P_i}$
for all $i$. For arbitrarily large primes $p$ in the resulting
progression there are an index $i$ and an integer $j$ with
\[
                   j\equiv j_i\pmod{M_i},\qquad
                   W_i d_i^j\equiv1\pmod p .
\]
We may impose further compatible congruences on $p$ satisfying the
hypotheses of Lemma~\ref{lem:order} and take $j$ arbitrarily large
in absolute value with either sign.
\end{corollary}

\begin{proof}
Changing $\sigma$ negates the class of $P$. In
$\leg{\sigma}{p}\leg{P}{p}$ the change in the first factor cancels
the change in the reciprocity sign since $p\equiv3\pmod4$.
The remaining symbol $\leg{p}{P}=\leg{c}{P}$ changes sign since $c<0$,
while $\leg{b}{p}$ is fixed. This gives the required sign.
Dirichlet's theorem supplies the $P_i$, and $c\neq1$ ensures
$c\not\equiv1\pmod{P_i}$ for large $P_i$.

The valuations at the $P_i$ show that the $d_i$ are multiplicatively
independent. Apply Lemma~\ref{lem:order} to the combined progression.
For the resulting $p$ and $i$, $W_i d_i^{j_i}$ is a square and
$d_i^{M_i}$ generates the squares. This gives $j$, which we may
change by multiples of $M_i(p-1)$.
\end{proof}

\section{Constructing the polynomials in dimensions at least five}\label{sec:norm}

Let $n\geq5$. Take $q$ monic of degree $s$, quadratic for odd $n$
and cubic for even $n$. Since $n-s-1\geq2$, we can use the first
two coefficients of \eqref{eq:linear}. We shall make $\cL(q)/(hS)$
or $\cL(xq)/(hS)$ a unit at every prime outside a fixed finite set.
This gives local solvability there. Section~\ref{sec:large} treats
the remaining primes.

\subsection{Two ways of preserving a norm}
Choose the remainder $\ep\rho$ of $F_0$ modulo $q$ first. Put
$D=q(0)\neq0$ and $W=\rho(0)$. Monicity and $F_0(0)=\ep$ give
\begin{equation}\label{eq:F0}
      F_0=\ep\rho+q\left(x^{n-s}+\ep\frac{1-W}{D}+xH_0\right),
          \qquad \deg H_0<d-s .
\end{equation}
For $q,\rho,H_0$ integral, $F_0$ is integral precisely when $D\mid1-W$.
Write $N_q\rho=\Res(q,\rho)$ for the norm of $\rho$ in $\Q[x]/(q)$.
Since $(-1)^{ns}\ep^s=1$, we want $\Res(F_0,q)=N_q\rho=C$, with
$C=KS$. We vary $q$ to control the coefficients of \eqref{eq:linear}
and $\rho$ to arrange $D\mid1-W$.

For $W\neq0$ we can vary $q$ along the line
\begin{equation}\label{eq:line}
                           q\longmapsto q+t\rho/W
\end{equation}
without changing its values at the roots of $\rho$. Thus the norm
is unchanged, $D$ increases by $t$, and the coefficients of the
unknowns in \eqref{eq:linear} vary affinely with $t$.

Next fix $q$. For $\nu\in\Z$ put in $\Q[x]/(q)$
\begin{equation}\label{eq:unit}
                U_0=\rho^s/C,\qquad \rho'=\rho U_0^\nu .
\end{equation}
Since $N_q U_0=1$, $\rho'$ still has norm $C$. For integrality we
arrange, for some $\xi\in\Z$,
\begin{equation}\label{eq:multiple}
                  q\equiv(x-\xi)^s,\qquad \rho(\xi)\equiv0\pmod C.
\end{equation}
Then $\rho^s\equiv0$ modulo $(q,C)$, so $U_0$ is integral and hence
a unit. For $p\mid D$, $p\nmid C$, we get
\begin{equation}\label{eq:last}
                   \rho'(0)\equiv W(W^s/C)^\nu\pmod p.
\end{equation}
At the last prime $p\mid D$, Corollary~\ref{cor:power} will give
$\nu$ with $\rho'(0)\equiv1\pmod p$.

\subsection{Coordinates for the norm equation}
To exhibit the freedom in $D$, divide $q$ by $\rho$, assuming
$\deg\rho=s-1$ and $W\neq0$. With $a$ the leading coefficient of
$\rho$, write
\begin{equation}\label{eq:division}
                 aq=(x+t)\rho+E,\qquad t=\frac{aD-E(0)}{W}.
\end{equation}
In degree two take
\begin{equation}\label{eq:coords2}
  \rho=W+Zx,\qquad a=Z,\qquad E=C/Z,\qquad
  q=x^2+\frac{W^2+DZ^2-C}{WZ}x+D.
\end{equation}
Indeed $N_q\rho=Z^2q(-W/Z)=C$. In degree three take
\begin{equation}\label{eq:coords3}
 \begin{gathered}
       \rho=W+ux+Ax^2,\qquad a=A,\qquad E=V+Yx,\\
       u=\frac{AV^2+WY^2-C}{VY}.
 \end{gathered}
\end{equation}
For the two roots $\alpha,\alpha'$ of $\rho$, counted with multiplicity,
\[
      N_q\rho=A^3q(\alpha)q(\alpha')=AE(\alpha)E(\alpha')
                  =AV^2-uVY+WY^2=C .
\]
Conversely, division gives these formulas whenever the denominators
are nonzero. In degree three $t=[x^2]q-u/A$ and $E=Aq-(x+t)\rho$,
where $[x^i]$ denotes coefficient extraction.

\subsection{Simultaneous approximation}
We must approximate local solutions of the norm equation at
finitely many primes and keep the first two coefficients of
\eqref{eq:linear} relatively prime elsewhere. For $L=\cL/h$ these
are the entries of $J(q)/S$ below.

\begin{lemma}\label{lem:approx}
Let $s\in\{2,3\}$, $d\geq s+2$ and let $C<0$ and $A>0$ be coprime
integers, with $A=1$ if $s=2$. For a rational linear form $L$ on
polynomials of degree less than $d$ put
\[
               J(f)=\binom{L(f)}{L(xf)}\quad(\deg f<d-1),\qquad
               \Delta_0=\det(J(1),J(x)).
\]
Suppose $\Delta_0\neq0$. Let $\mathcal B$ be a finite set of primes
containing the prime divisors of $AC$, the primes at most $N+2$ for
$N$ as in Lemma~\ref{lem:order}, and the primes where $L$ is not
integral or $\Delta_0$ is not a unit.

At each $\ell\in\mathcal B$ let $q,\rho\in\Z_\ell[x]$ be as in
\eqref{eq:division}--\eqref{eq:coords3}, with $q$ monic of degree
$s$. Assume $D,W$ and $Z$ or $V,Y$ are nonzero, $D\mid1-W$,
and $A\mid u$ if $s=3$. At the primes
dividing $C$ assume also \eqref{eq:multiple}.

Then there are integral polynomials $q,\rho$ arbitrarily close to all
the given local polynomials, with $q$ monic of degree $s$,
$\deg\rho<s$, $N_q\rho=C$, $D\neq0$, $D\mid1-W$, and
\[
                     J(q)\not\equiv0\pmod\ell
                          \qquad(\ell\notin\mathcal B).
\]
The leading coefficient of $\rho$ may change.
\end{lemma}

\begin{proof}
We choose $D$ with one large prime factor $p$ still to be determined.
Varying $p$ will keep the two entries of $J(q)$ relatively prime
outside $\mathcal B$. We save the change of remainder in \eqref{eq:unit}
for the last congruence $W\equiv1\pmod p$.

For a nonzero parameter $b$ put
$b_f=\prod_{\ell\in\mathcal B}\ell^{\nu_\ell(b)}$ using its local
valuations. Choose $b/b_f$ in the corresponding unit classes, retaining
enough digits for all divisions. In degree three $V,Y$ are locally
integral, as $A\mid u$ makes $t$ integral.

\smallskip
\noindent\emph{The two constant terms.}
We will take
\[
                   D=D_fL_0p,\qquad W=W_f\sigma P,
\]
where $L_0,p,P$ are large positive primes outside $\mathcal B$ and
$\sigma=\pm1$. We choose $L_0$ first, prepare several choices of $P$
and choose $p$ last. The classes of $D/D_f$ determine those of $p$
once $L_0$ is chosen. By Dirichlet's theorem we can take $L_0$ so
that $p\equiv3\pmod4$ and $p\not\equiv1\pmod\ell$ for every odd
$\ell\in\mathcal B$. This fixes one class of $L_0$ modulo four and
excludes one unit class at each odd prime.

At $L_0$ require $W\equiv1$ and $J(q)\not\equiv0$. Since $D=0$ in
the residue field, in degree two we have $q=x^2+(1-C)x/Z$.
In degree three take $Y=1$, giving
\[
                   Aq=Ax^3+\frac{1-C}{V}x^2+(1+C-AV^2)x .
\]
We can choose a unit $Z$ or $V$ with $J(q)\neq0$, since $J(x)\neq0$
and $1-C\neq0$ for $L_0$ large. Indeed, the cubics displayed above
span $x,x^2,x^3$. After multiplication by $V$ their three coefficients
are linearly independent polynomials of degree at most three in $V$.

\smallskip
\noindent\emph{The direction of the line.}
As $D$ varies, $J(q)$ runs along a line of direction $J(\rho)$.
We want this direction to be nonzero modulo every prime outside
$\mathcal B\cup\{L_0\}$. We also require that
\begin{equation}\label{eq:avoid-delta}
        \Delta(W)=\det\big(J(\rho),J(x\rho+E)\big)
                  =a\det\big(J(\rho),J(q)\big)
\end{equation}
be a nonzero polynomial in $W$. The first expression is independent
of $D$. Once we choose $W$ with $\Delta(W)\neq0$, only the prime
divisors of $\Delta(W)$ can divide both entries of $J(q)$ outside
$\mathcal B$. At each of these where $W$ is a unit and $J(\rho)$
is nonzero, at most one value of $D$ is forbidden.

For $s=2$ take $Z=Z_fZ_1$ with $Z_1$ a large signed prime such that
the congruences hold, including the one at $L_0$, and $C$ is a square
modulo $Z_1$. This is possible by the sign argument in
Section~\ref{sec:basis}, since $C<0$. Either solution of
$W^2\equiv C\pmod{Z_1}$ makes $q$ integral there. The two
entries of $J(\rho)$ cannot vanish together outside $\mathcal B$
since $\Delta_0$ is a unit and $W,Z$ have no common prime there.
The coefficient of $W^2$ in \eqref{eq:avoid-delta} is $\Delta_0$.

For $s=3$ there is a unique rational pair $(W_*,u_*)$ such that
$J(W_*+u_*x+Ax^2)=0$. It is integral at each $\ell\notin\mathcal B$
and remains the unique solution modulo $\ell$.
Take $Y=Y_fY_1$ with $Y_1$ a large signed prime satisfying the
congruences and making $C/A$ a square modulo $Y_1$. Require $C/Y^2\neq W_*$ over $\Q$. Next take
$V=-V_fV_1$ for a large positive prime $V_1$ with the required classes
and $AV^2\equiv C\pmod{Y_1}$. Require
\[
                     W\equiv C/Y^2\not\equiv W_*\pmod{V_1}.
\]
Only finitely many primes $V_1$ fail the inequality. These choices
make $u$ integral at both new primes. The coefficient of $W^2$ in
$\Delta(W)$ is
\[
         \det\big(J(1+(Y/V)x),J(x+(Y/V)x^2)\big)
                    \longrightarrow\Delta_0\quad(V_1\to\infty).
\]
If $J(\rho)$ vanishes modulo a prime outside $\mathcal B$, then
$(W,u)\equiv(W_*,u_*)$ there. Hence the prime divides the numerator
of $AV^2-u_*VY+W_*Y^2-C$, nonzero for large $V_1$. At each such
prime other than $L_0,V_1$, take $W$ nonzero and distinct from $W_*$
modulo the prime.

\smallskip
\noindent\emph{The candidates.}
To make $q$ integral at $P$ we require
\[
            p\equiv c\pmod P,\qquad
            c=\frac1{D_fL_0}
             \begin{cases}C/Z^2& s=2,\\ V/A& s=3.\end{cases}
\]
This follows from the numerator of the linear coefficient in
\eqref{eq:coords2}, or from $t=(AD-V)/W$ in \eqref{eq:division}.
Our choices of signs ensure $c<0$ in both cases. Refine the classes
of $\sigma P=W/W_f$ modulo eight and at the odd primes dividing the
numerator or denominator of $c$. Corollary~\ref{cor:power} with
$b=W_f$ now determines the sign $\sigma$.

Choose $N$ distinct large primes $P_i$ in the resulting progression,
putting $W_i=W_f\sigma P_i$. We may require $\Delta(W_i)\neq0$ and
$\Delta(W_i)$ a unit at every other $P_j$. Indeed, take each new
prime larger than the prime divisors of all preceding values and
avoid at most two classes at each preceding prime. We also avoid
the earlier primes, the denominators of $\Delta$ and the prime
divisors of its leading coefficient.

\smallskip
\noindent\emph{The two coefficients.}
At $P_i$ the condition $p\equiv c\pmod{P_i}$ makes $q$ integral for
the $i$th candidate. Lifting $p$ by one digit varies $q$ modulo $P_i$
by arbitrary multiples of $\rho$, by \eqref{eq:line} and
$\nu_{P_i}(W_i)=1$. Thus we can arrange $J(q)\neq0$ there. The other
candidates already work at $P_i$ by \eqref{eq:avoid-delta}.

Outside $\mathcal B\cup\{L_0,P_1,\ldots,P_N\}$ all candidates give
integral $q,\rho$. We need only consider primes $\ell$ dividing
some $\Delta(W_i)$. For each candidate, at most one class of $p$
makes $J(q)$ vanish, since $J(\rho)\neq0$ and $D_fL_0/W_i$ is a
unit modulo $\ell$. As $\ell>N+2$, we may avoid all these classes
as well as zero and one. At $L_0$ just avoid zero and one.

\smallskip
\noindent\emph{Changing the remainder.}
The conditions on $p$ give one progression as in
Corollary~\ref{cor:power}. For each candidate the local congruences
give \eqref{eq:multiple}, so $U_0$ in \eqref{eq:unit} is an integral
unit. We want $U_0^M$ to be one modulo $L_0$ and to the required
precisions at $\mathcal B$, including enough digits to preserve
$D_f\mid1-W$. Before choosing $p$, take $M$ to be an even common
multiple of the orders of $\GL_s$ over the fixed residue rings.

Apply Corollary~\ref{cor:power} with $M_i=M$, $j_i=0$. It gives
$p$, a candidate $W_i$ and $\nu\equiv0\pmod M$ such that
$W_i(W_i^s/C)^\nu\equiv1\pmod p$. By \eqref{eq:last} the new
remainder has constant term one modulo $p$, and still one modulo
$D_fL_0$. Replacing $\rho$ by the representative of $\rho U_0^\nu$
of degree less than $s$ proves the lemma.
\end{proof}

\section{The local choices in dimensions at least five}\label{sec:large}

\begin{theorem}\label{thm:large}
For $n\geq5$ every element of $\SL_n(\Z)$ is a commutator in $\SL_n(\Z)$.
\end{theorem}

We will apply Lemma~\ref{lem:approx} with $C=KS$ and $L=\cL/h$.
We call the primes dividing $r$ the \emph{scalar primes}, since
these are precisely the primes modulo which $g$ is scalar.
Since $S\gamma\equiv1\pmod r$ and $K=\det U$, \eqref{eq:U} gives
\begin{equation}\label{eq:C}
             C\equiv\gamma^{n(n-3)/2}\equiv
               \begin{cases}
                   1&\text{if }n\text{ is odd},\\
                   \gamma^{n/2}&\text{if }n\text{ is even}
               \end{cases}\pmod r .
\end{equation}
In odd dimension we can start with a quadratic and $\rho=1$ modulo
each prime dividing $r$. In even dimension, if $\gamma$ has order $n$
modulo an odd prime power dividing $r$, we need norm $-1$ there.
We use cubics throughout the even case.

\subsection{Choosing the basis at the scalar primes}
Fix a prime $\ell\mid r$. Write $s_0=(\gamma S-1)/r$ and
$L_i=L(x^{i-1})=\cL_i/h$. Since $\ell\mid\tau$ by
Lemma~\ref{lem:identity}, \eqref{eq:U} and \eqref{eq:L} give
\begin{equation}\label{eq:local-row}
       R\equiv M-\gamma^{-1}HP-s_0P,\qquad
       L_i\equiv\lambda_i\frac{1-\gamma^{-i}}{h}\pmod\ell.
\end{equation}
The factor $(1-\gamma^{-i})/h$ vanishes modulo $\ell$ precisely
when $d_\ell\mid i$, where $d_\ell$ is the order of $\gamma$ modulo
$\ell$ if this order exceeds one, and $\ell$ otherwise. In the
latter case $(1-\gamma^{-1})/h$ is a unit, so the assertion follows
from the geometric sum. Taking $i=n$ gives $d_\ell\mid n$. Thus
both end factors, at $1$ and $d$, are nonzero.

\begin{lemma}\label{lem:local-basis}
We can choose adapted coordinates of determinant one modulo $\ell$
with $L_1\neq0$ for every $s_0$ if $n$ is odd, or $L_d\neq0$ for
some $s_0$ if $n$ is even. In either case $R$ has rank $k$ for
the indicated values of $s_0$.
\end{lemma}

\begin{proof}
Choose $f$ so that $f,fH$ are independent over $\F_\ell$. By
\eqref{eq:local-row} it suffices to make the minor of $R$ obtained
by deleting the first or last row, respectively, nonzero.

Suppose first that $n$ is odd. Then $\ell$ is odd, since a unit of
odd order modulo a power of two is one. Put
$D=\gamma^{-1}H|_{\cW}\colon\cW\to\cV$. To make its entries below
the first subdiagonal zero, take $\cV_0=\cV$, $\cV_1=\cW$ and
$\cV_{j+1}=D^{-1}\cV_j$. Each inclusion has codimension one until
the sequence stabilizes. Use companion blocks on the stable subspace,
then extend the basis along the flag, ending with $e_d$.

Scale the first $k$ vectors by units $b_i$, with $b_{k+1}=1$. The
$i$th subdiagonal entry is multiplied by $b_i/b_{i+1}$. We want all
these entries different from one, so that deleting the first row of
$R$ gives a triangular matrix with nonzero diagonal. For $\ell\geq5$
choose $b_k,\ldots,b_3$ successively, then fix $b_1b_2$ so that
the determinant is one. The remaining restrictions exclude at most three
values of $b_2$, one from the second entry and at most two from the
first. For $\ell=3$ choose all the scalings in descending order. If
necessary negate the entire basis and $f$, which corrects the
determinant and leaves the entries unchanged.

Suppose now that $n$ is even. Fix $e_d,e_n$. Project
$\gamma^{-1}H|_{\cW}$ onto $\cW$ along $e_d$ and add $s_0 I$, choosing
$s_0$ so that the resulting operator $T$ is nonzero. After deleting
the last row of $R$, we need a basis of $\cW$ of the required
determinant for which the vectors
\begin{equation}\label{eq:differences}
             e_2-Te_1,\quad e_3-Te_2,\quad\ldots,\quad
             e_k-Te_{k-1},\quad Te_k
\end{equation}
are independent.

If $T$ has rank $a<k$, choose a basis $e_1,\ldots,e_a$ of its image
so that the first $a-1$ differences are independent. After $i$ choices
avoid the span of the vectors chosen and the translate by $Te_i$ of
the span of the preceding differences. Their sizes sum to at most
$\ell^i+\ell^{i-1}<\ell^a$. Next take $e_k$ outside the image with
$Te_k$ outside the span of these differences. Two proper subspaces
cannot cover $\cW$. Complete the basis and scale $e_k$ to correct the
determinant. The remaining differences project to a basis modulo
the image.

Now suppose $T$ is invertible. If $T$ is scalar, any basis works.
Otherwise choose $e_k$ with $e_k,T^{-1}e_k$ independent. Working
backwards to $e_2$, keep the vectors chosen independent together with
$T^{-1}e_k$ and the corresponding last vectors of
\eqref{eq:differences} independent. After $i$
choices the two restrictions exclude at most
$\ell^{i+1}+\ell^i<\ell^k$ vectors for $i\leq k-2$. Let $\cW_1$ be
the span of $e_2,\ldots,e_k$ and $\cW_2$ the span of the last $k-1$
vectors in \eqref{eq:differences}. We have $T\cW_1\neq \cW_2$, since
otherwise $e_k-Te_{k-1}\in T\cW_1$ would give $T^{-1}e_k\in \cW_1$.
The vectors $e_1$ giving the required determinant form a translate of
$\cW_1$, while the excluded vectors form a translate of $T^{-1}\cW_2$. These
hyperplanes have different directions, proving the claim.
\end{proof}

\subsection{A cubic giving norm \texorpdfstring{$-1$}{-1}}
We want an $n$th power $u$ in $\F_{\ell^3}$ with $1+u$ of norm
$-1$. The key is to require $u^\ell=-1-1/u$.

\begin{lemma}\label{lem:cubic}
Let $\ell\geq5$ be prime and $n=n'\ell^a$ be even, with $n'\mid\ell-1$.
There is a monic irreducible cubic $q$ over $\F_\ell$ such that
$N_q(x^n+1)=-1$ and the remainder of $x^n+1$ modulo $q$ has degree two.
\end{lemma}

\begin{proof}
Put $b=(\ell-1)/n'$ and $T(t)=-1-1/t$. The polynomial
$t^{\ell+1}+t+1$ has $\ell+1$ distinct roots, since its derivative
is $t^\ell+1$. On these roots the Frobenius acts by $T$, which
has order three. At most two roots are fixed. All the others have
degree three and satisfy
\[
         tT(t)T^2(t)=1,\qquad (1+t)(1+T(t))(1+T^2(t))=-1 .
\]
By cyclicity of $\F_{\ell^3}^\times$, the elements of norm one are
precisely the $(\ell-1)$st powers. We can therefore take
$\alpha\in\F_{\ell^3}$ with $\alpha^{n'}=t$. Write $t_i=T^i(t)$,
with indices modulo three. Since $\alpha^n=t_a$, the minimal polynomial
of $\alpha$ has the desired norm property.

If the remainder has degree at most one, $\alpha$ is affine linear
in $t_a$ over $\F_\ell$, since $1+t_a\notin\F_\ell$. Compare the
differences of their conjugates. Using $\alpha^\ell/\alpha=t^b$ and
$\alpha^{\ell^2}/\alpha=(-1-t)^b$ gives
\[
       \frac{(-1-t)^b-1}{t^b-1}
            =\frac{t_{a+2}-t_a}{t_{a+1}-t_a}=\frac{t_a}{1+t_a}.
\]
According as $a\equiv0,1,2\pmod3$, the right hand side is $t/(1+t)$,
$1+t$ or $-1/t$. In no case is the equality an identity in $t$.
Indeed the left hand side is finite and nonzero at infinity, which
excludes the last two cases. In the first, clearing denominators
gives a polynomial with coefficient $(-1)^b(b+1)\neq0$ at $t^b$.
For fixed $a$ the degree is at most $b+1\leq(\ell+1)/2$.
There are at least $\ell-1$ nonrational roots, so one works.
\end{proof}

\subsection{Solving the equation at the scalar primes}
We call $x^jq$, $0\leq j<d-s$, the shifts of $q$. The coefficients
of the unknowns in \eqref{eq:linear} are $L(x^jq)/S$. We use
Hensel's lemma, also for systems with invertible Jacobian.

\begin{lemma}\label{lem:scalar-high}
Fix $\ell\mid r$ and choose the basis as in Lemma~\ref{lem:local-basis}.
Over $\Z_\ell$ we can choose $S$ with $S\gamma\equiv1\pmod r$,
local data for Lemma~\ref{lem:approx} with $C=KS$ (including $A$
when $s=3$), and $H_0$ in \eqref{eq:F0} so that $F_0$ satisfies
the coefficient congruences in \eqref{eq:scalar} and
\eqref{eq:linear} has a solution with some $L(x^jq)\neq0$.
These properties persist under sufficiently small changes of the
data in the norm coordinates.
\end{lemma}

\begin{proof}
Since $U$ is invertible over $\Z_\ell$ and $S$ is a unit,
$\Psi(F_0)/(rS)$ is integral once the coefficient congruences hold.
A unit among the $L(x^jq)$ then suffices. In odd dimension we
instead compare the valuations of the first coefficient and the
constant term.

\smallskip
\noindent\emph{Odd dimension.}
By \eqref{eq:C} we can take $S=1/K$, so $C=1$. Write
$a=\nu_\ell(\tau)$ and put
\[
        D=\tau D_1,\qquad Z=\tau z_1,\qquad
        q=x^2+DZx+D,\qquad \rho=1+Zx .
\]
Take $H_0=0$. Then $N_q\rho=1$ and
\[
          F_0=x^n+DZx^{n-1}+Dx^{n-2}+\ep Zx+\ep
\]
satisfies the coefficient congruences. Since $L_1$ is a unit, choose
$D_1\neq0$ so $L_3+DL_1\not\equiv0\pmod{\ell^{a+1}}$. This excludes
at most one residue for $D_1$. Since $\ell^{2a}\mid DZ$, we have
$\nu_\ell(L(q))\leq a$. On the other hand
\[
     \frac{\Psi(F_0)}r=\frac{\Psi(x^n+\ep)}r+D_1 L_{n-2}
                           +z_1(\ep L_1+D L_{n-1}).
\]
The coefficient of $z_1$ is a unit. Choose $z_1\ne0$ with
$\ell^a\mid\Psi(F_0)/r$ and solve for $t_0$.

\smallskip
\noindent\emph{Even dimension.}
Write $t=\nu_\ell(r)$ and let $e$ be the order of $\gamma$ modulo
$\ell^t$. By Lemma~\ref{lem:identity}, $e>1$, and $e\mid n$. Fix
$s_0$ modulo $\ell$ as in Lemma~\ref{lem:local-basis}, so $L_d$ is a
unit. This fixes $S$ modulo $\ell^{t+1}$. Take $\rho$ to be the
remainder of $F_0$ modulo $q$, allowing $D=0$ for now.

\smallskip
\noindent\emph{A root at one.}
If $e<n$, put $i=n-e\geq3$. If $e=n$ and $\ell=3$, then $n=2\cdot3^a$
and we put $i=n-n/3$. In both cases choose $S$ so that $C=KS\neq1$
in $\Z_\ell$ and take
\[
          F_0=x^n+(C-2)x^i+1,\qquad q=x^2(x-1),\qquad
          \rho=1+(C-1)x^2 .
\]
Indeed $F_0(1)=C$, so $N_q\rho=C$. If $e<n$ the coefficient at $i$
is allowed since $e\mid i$. In the second case $\gamma^i$ has order
three modulo $3^t$, so it is one modulo $3^{t-1}$. Also $3\mid C-2$
by \eqref{eq:C}. If $L(x^jq)$ vanished modulo $\ell$ for every
$0\leq j<d-3$, then $L_3,\ldots,L_d$ would all be equal. One of
these entries vanishes by \eqref{eq:local-row}, since $d_\ell$ is
a proper divisor of $n$ and has a multiple between $3$ and $n-1$.
This contradicts the choice of $L_d$.

\smallskip
\noindent\emph{Full order at two.}
If $e=n$ and $\ell=2$, then $n=2^a\geq8$, $t\geq a+2$ and
$\nu_2(\gamma^2-1)=t-a+1$. Indeed $\gamma^2\equiv1\pmod8$ and each
further squaring increases the valuation of the difference from one
by one. Thus $C\equiv\gamma^{n/2}\equiv1+2^{t-1}\pmod{2^t}$. Take
\[
 \begin{gathered}
          A=(C-1)/4,\qquad q=x^2(x-2),\qquad \rho=1+Ax^2,\\
          F_0=x^n+(A/2-2^{n-4})x^4-Ax^2+1.
 \end{gathered}
\]
Here $\nu_2(A)=t-3$, and the coefficient conditions follow from
$\nu_2(\gamma^4-1)=t-a+2$, $t\geq a+2$ and $n-4\geq a-2$.
We have $F_0(2)=C$ and $F_0\equiv1\pmod{x^2}$, which gives the
stated remainder and norm. Since $q\equiv x^3\pmod2$, the last
shift gives $L(x^{d-4}q)\equiv L_d\pmod2$.

\smallskip
\noindent\emph{Full order at $\ell\geq5$.}
Here $n=n'\ell^a$ with $n'\mid\ell-1$ and
$C\equiv-1\pmod{\ell^t}$. Start with $F_0=x^n+1$ and a cubic
from Lemma~\ref{lem:cubic}. We can replace a root $\alpha$ of $q$
by $\zeta\alpha$ for any $\zeta\in\F_\ell$ satisfying $\zeta^n=1$,
preserving both the norm and the degree of the remainder.

For $n\geq8$ the choices $\alpha,-\alpha$ give distinct irreducible
cubics, since a set of three nonzero conjugates cannot be preserved
by negation. Their products by $1,x,x^2$ are independent by
coprimality, hence span all polynomials of degree less than six.
Together with the higher shifts they span all polynomials of degree
less than $d$. For $n=6$ we have $\ell\equiv1\pmod6$. Averaging
the six cubics $\zeta^3q(x/\zeta)$ gives $x^3$, since the sums of the
first three powers of the sixth roots vanish. Hence the average of
their products by $x$ is $x^4=e_d$. In either case $L_d$ being a
unit ensures that $L$ takes a unit value on at least one shift.

We explain how to lift the norm to $C$. Work first in the free cubic
algebra over $\Z_\ell$ given by any monic lift of $q$, writing $\alpha$
for the class of $x$. If $a=0$, $F_0'(\alpha)$ is a unit. For $j\geq1$
replace $\alpha$ by
\[
                   \alpha'=\alpha+\ell^j b\frac{F_0(\alpha)}{F_0'(\alpha)} .
\]
Then $F_0(\alpha')\equiv(1+\ell^j b)F_0(\alpha)\pmod{\ell^{j+1}}$,
so the norm is multiplied by $1+3\ell^j b$ to this precision. Since
$\ell\geq5$ we can choose its next digit arbitrarily. The powers
$1,\alpha',(\alpha')^2$ still form a basis, so $\alpha'$ satisfies
a monic cubic congruent to the preceding one modulo $\ell^j$.
Iterating gives the required lift.

If $a\geq1$, keep $q$ fixed. The terms $x^{in/\ell}$ for $1\leq i\leq3$
with coefficients in $\ell\Z_\ell$ are allowed, since $\gamma^{n/\ell}$
has order $\ell$ modulo $\ell^t$ and is one modulo $\ell^{t-1}$.
Their values at $\alpha$ form a basis modulo $\ell$, since
$\alpha^{n/\ell}$ has degree three by the construction in
Lemma~\ref{lem:cubic}. Choose $H$ in the $\Z_\ell$-span of the
three monomials with $H\equiv F_0$ modulo $(q,\ell)$. Adding
$\ell^j bH$ to $F_0$ gives the same change of norm as before.

\smallskip
\noindent\emph{Nonzero coordinates.}
In all three even cases $A=[x^2]\rho\neq0$ and $A\mid u=[x]\rho$,
since $u=0$ whenever $A$ is a nonunit. Perturb $q$ slightly to make
$D\neq0$, replacing $S$ by the new norm divided by $K$. For this
fixed $q$ the powers $x,x^2,x^3$ form a basis modulo $q$ over
$\Q_\ell$, so small changes in the interior coefficients of $F_0$
allow arbitrary sufficiently small changes in $\rho$. We can therefore
make $W,V,Y$ nonzero, updating $S$ in the same way. Indeed
$V=AD-t'W$, $Y=A[x]q-W-t'u$, where $t'=[x^2]q-u/A$, and none of
these expressions vanishes identically. Division by the monic $q$
gives $D\mid1-W$ and an integral $H_0$ in \eqref{eq:F0}.

All the divisibility and unit conditions persist to sufficiently
high precision. In odd dimension we keep the valuation of $L(q)$
and the divisibility of the constant term by the same power of $\ell$.
\end{proof}

\subsection{Putting the local choices together}
\begin{proof}[Proof of Theorem~\ref{thm:large}]
Apply Lemmas~\ref{lem:rankone} and~\ref{lem:identity}. At the primes
dividing $r$ choose bases as in Lemma~\ref{lem:local-basis} and lift
them simultaneously by Proposition~\ref{prop:basis}, taking $|K|>k+1$.
Lemma~\ref{lem:scalar-high} now gives local choices of $S$ and, in
degree three, of $A$. Approximating these by integers will fix $C=KS$
and $L$, hence the primes to consider in Lemma~\ref{lem:approx}.

\smallskip
\noindent\emph{Choosing $A$ and $S$.}
Regard the entries of $L=\cL/h$ as polynomials in $S$. By
Proposition~\ref{prop:basis}$(ii)$ they have no common complex zero.
Clearing denominators in a B\'ezout identity shows that they have
no common zero modulo any prime outside a finite set. Let
$\mathcal E$ consist of these exceptional primes and $2,3,5$, with
the prime divisors of $rK$ removed.

For $s=2$ put $A=1$. For $s=3$ write $A_\ell$ for the local leading
coefficient of $\rho$ at $\ell\mid r$ and take
$A=a_*\prod_{\ell\mid r}\ell^{\nu_\ell(A_\ell)}$.
By Dirichlet's theorem we can choose $a_*$ a large positive prime
outside $\mathcal E$ and prime to $rK$ so that $A$ is as close
as needed to each $A_\ell$. We retain enough digits throughout for
Lemma~\ref{lem:scalar-high} and the divisions in
\eqref{eq:division}--\eqref{eq:coords3}.

In the cubic case we must also deal with $a_*$. Start with
$S\equiv1/K\pmod{a_*}$, so $L$ is nonzero modulo $a_*$. Choose
a monic cubic $q$ with unit constant term $D$ such that $L$ takes a
unit value on some shift. Indeed, monic cubics with $D$ a unit span
all polynomials of degree at most three, so their shifts span all
degrees less than $d$. For any lift put
\[
      t=W=1,\qquad u=A([x^2]q-1),\qquad
      V=AD-1,\qquad Y=A[x]q-1-u .
\]
Then \eqref{eq:division} holds, $V,Y$ are units and
$N_q\rho\equiv1\pmod{a_*}$. Require $S$ to be sufficiently close to
$N_q\rho/K$. Using $KS$ for $C$ in \eqref{eq:coords3}, we recover
$u$ and $q$ to the desired precision, in particular $A\mid u$
locally. We take $H_0=0$ here.

Modulo $K$ choose a nonzero $S$ such that $\lambda$ does not
vanish on $\ker U$. This is possible since $\deg\lambda\leq k$,
$|K|>k+1$ and $\lambda_*$ works by Proposition~\ref{prop:basis}$(i)$.
For $\ell\in\mathcal E$ take $S\equiv0\pmod\ell$. Combine all the
conditions on $S$ by the Chinese remainder theorem. In the resulting
progression choose $S$ with $C=KS<0$ and $\Delta_0=L_1L_3-L_2^2\neq0$,
using Proposition~\ref{prop:basis}$(ii)$.

We now have $(C,rA)=(K,S)=1$. Also $R$ is primitive, since $\lambda$ is
nonzero modulo every prime. At primes dividing $rK$ this holds by
construction, at those dividing $S$ by \eqref{eq:evalS}, and
elsewhere by $L=\lambda(I-SU^{-1})/h\neq0$ in the residue field.
Fix $\mathcal B$ as in Lemma~\ref{lem:approx}, including all prime
divisors of $r$. Choose $\xi$ by
\[
                    \xi\equiv\beta\pmod K,\qquad
                    \xi\equiv T\equiv-1/r\pmod S .
\]
Then \eqref{eq:multiple} gives both \eqref{eq:qtests} for $q$ and
\eqref{eq:tests} for $F_0$ in \eqref{eq:F0}.

\smallskip
\noindent\emph{The primes dividing $C$.}
Fix $\ell\mid C$. We want \eqref{eq:multiple} and local solvability
of the linear equation. Both evaluations can be treated together.
Put $\widehat L=K\cL$ and $\widehat\Psi=K\Psi$, which are integral
at $\ell$. Modulo $C$ in $\Z_\ell$ we have, for some unit $b$,
\begin{equation}\label{eq:two-eval}
              \widehat L(v)\equiv b v(\xi),\qquad
              \widehat\Psi(F)\equiv bF(\xi)/\xi .
\end{equation}
At $\ell\mid S$ this follows from \eqref{eq:error} and
\eqref{eq:evalS}. For $\ell=|K|$ we have
$\widehat L=K\lambda-S\lambda\adj(U)$. Modulo $K$ the adjugate has
rank one and image $\ker U$, and its rows are proportional to
evaluation at $\beta$ by Lemma~\ref{lem:beta}. Our choice of $S$
gives the first congruence. For the second use \eqref{eq:yF}, since
$Up,U\delta$ vanish at $\beta$ modulo $K$.

Start with
\[
      q=(x-\xi)^s+z,\qquad
      \rho=\begin{cases}
          Z(x-\xi)&s=2,\\
          A(x-\xi)(x-\eta)&s=3,
      \end{cases}
\]
where $Z$ or $\eta-\xi$ is a unit. The norm is $Z^2z$ or
$A^3z((\eta-\xi)^3+z)$, respectively, so we can take $z\equiv0\pmod C$
with $N_q\rho=C$ by simple lifting. The constant term $D$ is a unit.
For $s=3$, $E$ reduces to $A(\eta-\xi)^2(x-\xi)$ modulo $\ell$,
so $V,Y$ are units.

Take $H_0=0$ in \eqref{eq:F0}. We keep $q,\rho$ fixed modulo $C$
and lift the two equations
\begin{equation}\label{eq:lift-two}
                         N_q\rho=C,\qquad \widehat\Psi(F_0)=0
\end{equation}
in the constant terms $D,W$. Both hold modulo $C$ by
\eqref{eq:two-eval}. The derivative of the norm in $D$ is a unit
by the formula in $z$. Its derivative in $W$ vanishes modulo $\ell$,
since the norm reduces to $\rho(\xi)^s$. The second equation has
unit derivative in $W$ by \eqref{eq:two-eval} and
$q(\xi)\equiv0\pmod C$. Hence the Jacobian is invertible.

To keep the linear equation solvable under small perturbations,
we want $\cL(q)\neq0$ over $\Q_\ell$. Since $\widehat L(1)$ is a
unit, fixing the higher coefficients of $q$ leaves just one exceptional
$D$ with $\widehat L(q)=0$. We may vary these coefficients in their
classes so that the exceptional polynomial has at least two distinct
roots. In degree two the exceptional $D$ is affine in the linear
coefficient, so a zero discriminant excludes at most two choices.
In degree three the quadratic coefficient determines any possible
triple root, which we can then exclude by the linear coefficient.

For this exceptional $q$, \eqref{eq:two-eval} gives $q(\xi)\equiv0\pmod C$,
so $D\equiv(-\xi)^s\pmod C$ is a unit. Fix this $q$.
The second equation in \eqref{eq:lift-two}
defines a line in the constant and linear coefficients of $\rho$,
since the multiplier of $[x]\rho$ is $\ep\widehat L(1)$. On this
line the norm cannot be identically $C$. Its expression as a product
of the values of $\rho$ at the roots of $q$ would force each value
to be constant. A nonzero change of degree at most one cannot vanish
at two distinct roots. Thus we need only avoid finitely many values
of $[x]\rho$ before lifting. Finally, if $W=0$, perturb it slightly
and solve again for $D$ using the norm equation. Local solvability
of \eqref{eq:linear} persists, since we started with a zero constant
term and a nonzero first coefficient.

\smallskip
\noindent\emph{The remaining primes of $\mathcal B$.}
Here $\ell>5$, $A,C$ are units and $L$ is nonzero modulo $\ell$.
It suffices to find a shift on which $L$ takes a unit value.
For $s=2$ take $W=Z=1$ in \eqref{eq:coords2} and vary the unit $D$.
Two distinct choices give
coprime quadratics since their difference is a nonzero multiple of
$x+1$ and their value at $-1$ is $C$. Their shifts span the
polynomials of degree less than $d$, since $d\geq4$.

For $s=3$ take $V=Y=1$, so $u=A+W-C$. Vary the unit $W$ and then
$t$ subject to $tW+1\neq0$. The cubics in \eqref{eq:division} span
all degrees at most three. Indeed varying $t$ puts $\rho$ in their
span. Varying $W$ supplies $x+1$ from $\rho$ and $x(x+1)$ from
$Aq-t\rho$. These and one $\rho$ span all degrees at most two, since
$\rho(-1)=C\neq0$. Monicity gives the last degree. Thus in either
case some choice works. Lift using the norm coordinates, taking
$H_0=0$.

\smallskip
\noindent\emph{Conclusion.}
Apply Lemma~\ref{lem:approx} to obtain $q,\rho$ and choose $H_0$
by the Chinese remainder theorem. Then \eqref{eq:F0} gives an
integral $F_0$ with $\Res(F_0,q)=KS$. The congruences on $F_0,q$
in Proposition~\ref{prop:criterion} hold by construction. We chose
the approximations so that \eqref{eq:linear} is solvable at every
prime in $\mathcal B$. At every other prime one of its first two
coefficients is a unit by the condition on $J(q)$. Hence it has an
integral solution. Taking $F$ as in \eqref{eq:variation} gives
$\Psi(F)=0$ without changing the congruences or the resultant.
Both parts of Proposition~\ref{prop:criterion} now apply, giving
$g$ as a commutator in $\SL_n(\Z)$.
\end{proof}

\section{Constructing the polynomials in dimension four}\label{sec:quadratic}

\begin{theorem}\label{thm:four}
Every element of $\SL_4(\Z)$ is a commutator in $\SL_4(\Z)$.
\end{theorem}

By Lemmas~\ref{lem:rankone}, \ref{lem:squarezero} and~\ref{lem:identity}
we may assume the hypotheses of Proposition~\ref{prop:basis}.
Here $d=3$ and $k=2$. For quadratic $q$, \eqref{eq:linear} has a
single unknown. Its coefficient must divide the constant term. We
shall fix this coefficient while retaining the freedom to vary both
$q$ and the remainder of $F$ modulo $q$.

\subsection{Fixing the coefficient}
We make the resultant a square by taking
\begin{equation}\label{eq:square}
           S=Kz^2,\qquad S\gamma\equiv1\pmod r,\qquad
           C=KS=K^2z^2 .
\end{equation}
Since $K\mid S$, $\Psi$ has integral coefficients. In the proof for
$n=4$ we use $A,B$ for scalars and write
\begin{equation}\label{eq:four-form}
     \Psi(F)=Af_1+Bf_2+Df_3+G,\qquad (A,B,D)=\cL,\qquad E=B^2-AD.
\end{equation}
Let $q=x^2+ux+v$. Adding $jxq$ to $F$ adds $j\cL(q)$ to $\Psi(F)$.
The key identity is
\[
       N_q(B-Ax)=B^2+ABu+A^2v=E+A\cL(q).
\]
We will arrange $AB\neq0$. Fixing this norm fixes $\cL(q)$ but
leaves us free to add multiples of $B-Ax$ to $q$, as in
\eqref{eq:line}. Given $w\neq0$ and $v$, put
\begin{equation}\label{eq:omega}
            u=\frac{z^2w^2-B^2-A^2v}{AB},\qquad
            \omega=\frac{B-Ax}{w},\qquad N_q\omega=z^2 .
\end{equation}
Write $\bar x=-u-x$ for the involution of $\Q[x]/(q)$. We vary
$K\bar\omega$, of norm $C$, by powers of a unit of norm one as in
\eqref{eq:unit}. For $b\geq0$ put
\begin{equation}\label{eq:power4}
       U_0=\frac{\bar\omega^2}{z^2},\qquad
       W+Zx=K\bar\omega U_0^b
             =K\frac{\bar\omega^{2b+1}}{z^{2b}}\pmod q .
\end{equation}
For $v\neq0$ take
\begin{equation}\label{eq:quartic}
       \Lambda=\frac{W-1}{v},\qquad
       F=q(x^2+jx-\Lambda)+W+Zx.
\end{equation}
Thus $F(0)=1$ and $\Res(F,q)=C$. The remaining coefficients are
\begin{equation}\label{eq:coeff4}
         f_1=jv-u\Lambda+Z,\qquad f_2=v+ju-\Lambda,\qquad
         f_3=u+j .
\end{equation}
The coefficient of $j$ in \eqref{eq:four-form} is therefore
\begin{equation}\label{eq:slope}
             \Delta=\cL(q)=Av+Bu+D=\frac{z^2w^2-E}{A}.
\end{equation}
Thus $w$ fixes $\Delta$, leaving $v$ and $b$ free. At each new
prime power dividing $\Delta$ we choose $v$ so that $q$ has a double
root. Taking powers in \eqref{eq:power4} then gives a linear congruence
in $b$. We first treat the primes dividing $r$, where we take $b=0$
(Section~\ref{sec:local}).

\subsection{A quadratic of norm \texorpdfstring{$-1$}{-1}}
If $\gamma$ has order four modulo an odd prime $\ell\mid r$, then
\eqref{eq:scalar} forces $F\equiv x^4+1\pmod\ell$, while
\eqref{eq:C} gives $C\equiv-1\pmod\ell$.

\begin{lemma}\label{lem:q4}
Let $\ell\equiv1\pmod4$ be prime. There is a monic quadratic
$q=x^2+ux+v$ over $\F_\ell$ such that
\[
             N_q(x^4+1)=-1,\qquad uvZ\neq0 ,
\]
where $W+Zx$ is the remainder of $x^4+1$ modulo $q$.
\end{lemma}

\begin{proof}
We look for $\alpha\in\F_{\ell^2}$ such that $Y=1+\alpha^4$
has norm $-1$. If $t^8+4$ is a nonsquare in $\F_\ell$, take $Y$ to
be a root of $Y^2+t^4Y-1=0$. Then $N(Y)=-1$ and $N(Y-1)=t^4$.
Since the norm sends a generator to a generator and $4\mid\ell-1$,
we can write $Y-1=\alpha^4$ with $\alpha\in\F_{\ell^2}$. Take $q$
to be the minimal polynomial of $\alpha$. Since $Y\notin\F_\ell$,
we have $Z\neq0$, and $\alpha^\ell\neq-\alpha$. Thus $uv\neq0$.

It remains to find $t$. Let $\chi$ be the quadratic character, extended
by zero, and let $H$ be the group of eighth powers in $\F_\ell^\times$,
of order $a$ and index $b=(8,\ell-1)$. Put $J(c)=\sum_{h\in H}\chi(h+c)$.
We have $J(0)=a$ and $J$ is constant on $4H$. Hence
\[
             a^2+aJ(4)^2\leq \sum_{c\in\F_\ell} J(c)^2
                      = a(\ell-1)-a(a-1).
\]
Indeed, for distinct $h,k$ the cross term is $-1$ since $(c+h)/(c+k)$
runs once through $\F_\ell\setminus\{1\}$ as $c$ varies outside $-k$.

If no such $t$ exists, then $J(4)\geq a-1$, so $(a-1)^2\leq\ell-2a$.
Since $\ell=ab+1$ this gives $a\leq b$, leaving only
$\ell=5,13,17,41$. For $13,17$ take $t=1$, and for $41$ take $t=2$.
For $\ell=5$ take $q=(x-1)^2$ directly.
\end{proof}

\section{The scalar primes in dimension four}\label{sec:local}

Fix a prime $\ell\mid r$ and work over $\Z_\ell$. The congruences
\eqref{eq:C} and \eqref{eq:local-row} hold also for $n=4$ by the
same calculation. We want the coefficient congruences and
$\Psi(F)=0$ to hold simultaneously.
Throughout this section we take $b=0$, so \eqref{eq:power4} reads
\begin{equation}\label{eq:start4}
             W+Zx=K\bar\omega=\frac K w(B+Au+Ax).
\end{equation}

\begin{proposition}\label{prop:four-local}
At the primes $\ell\mid r$ we can choose adapted bases with the same
determinant $1$ or $-1$ and choose $S=Kz^2\equiv\gamma^{-1}\pmod r$
locally so that $R$ is primitive. For each $\ell$ there are
$u,v,w,j\in\Z_\ell$ satisfying
\eqref{eq:omega} with $ABvw\Delta\neq0$ and $\omega,\Lambda$ integral,
such that the quartic \eqref{eq:quartic} satisfies \eqref{eq:scalar}.
These properties persist under sufficiently small changes of the basis
and of $z$ if we solve again for $v$ and $j$.
\end{proposition}

To prove the proposition, choose $f$ so that $f,fH$ are independent
modulo $\ell$ and so are $f,fH,fH^2$ whenever the minimal polynomial
of $H$ modulo $\ell$ has degree at least three. In an adapted basis write
\[
       HP=\mat{i&b_0\\j_0&i'\\\eta&\eta'},\qquad s_0=\frac{S\gamma-1}{r},
       \qquad n_1=s_0+Si,\qquad n_2=s_0+Si' .
\]
Then
\begin{equation}\label{eq:R4}
       R=\mat{-n_1&-Sb_0\\1-Sj_0&-n_2\\-S\eta&1-S\eta'} .
\end{equation}
The row $\lambda$ is the cross product of the columns of $R$.
Thus $R$ is primitive if some $\lambda_i$ is a unit. The plane
$\cW$ is invariant under $H$ modulo $\ell$ exactly when
$\eta\equiv\eta'\equiv0$. Otherwise we can take $\eta$ a unit and
$\eta'\equiv0$, and vary $i,j_0$ freely by translating $e_3$.
When $\eta'\equiv0$ we have, modulo $\ell$,
\begin{equation}\label{eq:minors4}
  \begin{aligned}
     \lambda_1&=1-Sj_0-S\eta n_2,\qquad \lambda_2=n_1+S^2b_0\eta,\\
     \lambda_3&=Sb_0 \lambda_1+\lambda_2 n_2 .
  \end{aligned}
\end{equation}
On an invariant plane replacing $e_1$ by $e_1+ye_2$ changes
$(i,j_0,i')$ to
\begin{equation}\label{eq:plane}
                  \big(i+yb_0,\ j_0+(i'-i)y-b_0y^2,\ i'-yb_0\big).
\end{equation}

By \eqref{eq:error}, $r\mid G$ and, once the coefficient congruences
hold, $r\mid\Psi(F)$. Replacing $j$ by $j+\tau t$ preserves these
congruences. We must solve
\[
                  \frac{\Psi(F)}r+\frac{\Delta}h\,t=0 .
\]
A unit $\Delta/h$ suffices. If $\ell=2$ and $\Delta/h$ is twice
a unit, we need $2r\mid\Psi(F)$.

For continuity, given $u,w$ we can solve the norm equation for
$v$ if $A\neq0$, then solve for $j$ if $\Delta\neq0$. We may allow
$B=0$ initially, since $B(0)=-1/r$ as a function of $S$ and a small
change of $z$ makes $B\neq0$. We can then vary $v,w$ slightly and
solve for $u,j$ using \eqref{eq:omega} and \eqref{eq:slope}.

Locally we often choose $u,Z$ instead. Put $a=B/A$ and $L=u+a$.
By \eqref{eq:start4}, the norm equation and \eqref{eq:slope},
\begin{align}
          &w=KA/Z,\qquad W=LZ,\qquad v=C/Z^2-aL,\label{eq:Rzero}\\
          &\Delta/A=C/Z^2-a^2+D/A .\label{eq:slope-Z}
\end{align}

\subsection{The odd primes}
Here $K\equiv\gamma^3\equiv S\pmod r$, so $S/K$ is a square for
every $s_0$. We first make $\lambda_1$ a unit, keeping $\lambda_2/\lambda_1$ free
modulo $\ell$. If $\eta$ is a unit and $\eta'\equiv0$, choose $j_0$
to make $\lambda_1\equiv1$ and vary $i$ to obtain any $\lambda_2$.
On an invariant plane $\lambda_1\equiv1-Sj_0$. This is one if the
restriction is scalar. Otherwise take $e_2$ off the eigenlines so
$b_0\not\equiv0$, and use \eqref{eq:plane} to avoid the at most two
values of $y$ for which $\lambda_1$ vanishes. Varying $s_0$ now gives
any $\lambda_2$. In either case the derivative of $\lambda_2/\lambda_1$ in the free
parameter is a unit.

We will take $j=-u$, so that $f_3=0$, and first arrange
$F\equiv x^4+1\pmod r$. By \eqref{eq:local-row}, $A$ is a unit and
$a\equiv(1+\gamma^{-1})\lambda_2/\lambda_1\pmod\ell$.
There are two cases, since $\gamma^4\equiv1\pmod r$ and
$\ell\mid\tau$. If $\gamma\equiv-1\pmod\ell$, the same holds
modulo $r$ locally. Then $a\equiv0$ and $C\equiv1\pmod r$.
Taking $u=Z=1$ in \eqref{eq:Rzero} gives $v\equiv W\equiv1\pmod r$.

Otherwise $\gamma$ has order four modulo $\ell$ and $C\equiv-1\pmod r$.
Choose $q$ by Lemma~\ref{lem:q4} and lift it so that
$N_q(x^4+1)\equiv-1\pmod r$. The lifting argument in
Lemma~\ref{lem:scalar-high} works in degree two as well. Indeed $4x^3$
is a unit modulo $(q,\ell)$ and the norm is multiplied by
$1+2\ell^m t$ modulo $\ell^{m+1}$ at step $m$, with $t$ arbitrary.
This works even for a double root. If $W+Zx$ is the remainder of
$x^4+1$ modulo this lift, choose the free parameter so that
$a\equiv W/Z-u\pmod r$.
This is possible since $1+\gamma^{-1}$ and the derivative above
are units. The norm condition gives the same $v$ in \eqref{eq:Rzero}
modulo $r$. The quartic then agrees with $x^4+1$ modulo $r$,
since the two have the same remainder, constant term and cubic
coefficient, and $v$ is a unit.

\smallskip
\noindent\emph{Lifting the linear equation.}
In both cases $u,v,Z$ are units. Keeping the basis and $S$ fixed,
we vary $u,Z$ in their classes modulo $r$ to solve
\[
       \Phi\coloneqq\frac vA\Psi(F)
         =v\big(Z-uv+a(v-u^2)+G/A\big)-L(LZ-1)=0 .
\]
We have $\Phi\equiv0\pmod r$. Put $t=2v-u^2$. Modulo $\ell$ we have
\[
             Z=ut,\qquad LZ=1+v(v-u^2),\qquad G=0.
\]
Differentiating with $dv=-a\,du-2(v+aL)\,dZ/Z$ gives
\[
   \Phi_u=-t(L^2+v),\qquad
   \Phi_Z=v-L^2-\frac{2(v+aL)}Z(Lt-2uv).
\]
Since $t$ is a unit, the first derivative vanishes only if
$v=-L^2$. In that case $\Phi_Z=4uL^3/t\neq0$. Hence we can lift.

We must also keep $\Delta\neq0$ in $\Q_\ell$. By \eqref{eq:slope-Z}
at most two values of $Z$ give $\Delta=0$. When lifting in $u$,
choose $Z$ outside this set. When lifting in $Z$, first perturb
$S$ slightly so that
\[
                       a^2(a^2-D/A)^3\neq KS .
\]
Indeed, at $S=0$ the left side vanishes to order at least three
by $\lambda_*=(1,-1/r,1/r^2)$, whereas the right side has a simple
zero. For each exceptional $Z$ the coefficient of $u^2$ in $\Phi$
is then $aC/Z^2-Z\neq0$. We can therefore choose $u$ in its class
modulo $r$ avoiding the roots of these quadratics before lifting.

\subsection{The prime two}
Write $2^\nu\parallel r$. By Lemma~\ref{lem:identity}, $\nu\geq2$.
For $S/K$ to be a square we need precisely $S\equiv K\pmod8$.
This holds automatically for $\nu\geq3$. If $\nu=2$, take
$\gamma=-1$ locally, changing $H$ by a scalar. Then \eqref{eq:Ufour}
gives
$K\equiv\gamma+ri'\pmod8$, so we need $s_0\equiv i'\pmod2$.
In all cases $C\equiv1\pmod8$. Also
\begin{equation}\label{eq:two}
       (A,B,D)/h\equiv(\lambda_1,0,\lambda_3)\pmod2,\qquad (r/2)\mid B.
\end{equation}
The first assertion follows from \eqref{eq:local-row}, the second
from \eqref{eq:U} and $\gamma^2\equiv1\pmod{r/2}$. For $v$ odd,
$\Delta/h$ is therefore odd exactly when $\lambda_1,\lambda_3$ have opposite
parities.

\smallskip
\noindent\emph{The case $\lambda_1$ odd and $\lambda_3$ even.}
Use \eqref{eq:Rzero} with $Z=u=1$ and $j=-1$. Then
\[
        v=C-a-a^2,\qquad \Lambda=a/v,\qquad
        f_1=1-C+a^2+a(1-1/v),\qquad f_3=0 .
\]
If $\gamma^2\equiv1\pmod r$, then $r\mid B$ and $\tau\mid a$.
Otherwise $\nu_2(\gamma^2-1)=\nu-1$, so $4\mid\tau$ and
$\tau/2\mid a$. Since $\tau\mid C-1$ in either case, $v$ is odd
and $\tau\mid f_1$. Also $f_2=v-1-a/v$ is even. These are the
required congruences. By \eqref{eq:two}, $\Delta/h$ is odd.

We now arrange these parities whenever possible, working modulo
two. If $\cW$ is not invariant and $\nu\geq3$, take $\eta=1$,
$\eta'=0$ and $n_2=1$. Choose $j_0,i$ to make $\lambda_1=1$, $\lambda_2=b_0$.
Then $\lambda_3=0$ by \eqref{eq:minors4}. If the restriction to $\cW$
is diagonalizable over $\F_2$, use an eigenbasis and take $n_2=0$.
For a Jordan block with $\nu\geq3$, take $e_1$ on the eigenline
and $n_2=1$. Again $\lambda_1=1$ and $\lambda_3=0$.

\smallskip
\noindent\emph{The remaining cases.}
We are left with an irreducible plane and, when $\nu=2$, a Jordan
block or a noninvariant plane. In the two invariant cases the minimal
polynomial of $H$ modulo two is quadratic by the choice of $f$.
The restriction and the quotient are nonscalar, so both have this
characteristic polynomial. In particular $\tr H$ is even. Expanding
$\det(\gamma I+rH)$ gives $\gamma^4\equiv1\pmod{2r}$, whence
$\gamma^2\equiv1\pmod r$. This last congruence also holds in the
remaining noninvariant case, where $\nu=2$. Thus $r\mid B$ in all
three cases.

On the invariant planes take $e_4=He_3-i e_3$ modulo two. We have
$fe_4=1$ and the quadratic relation makes the complement invariant.
Modulo two the two diagonal blocks of $H$ can then be taken to be
\begin{equation}\label{eq:binary-blocks}
 \begin{array}{c|cc}
         &\text{plane}&\text{complement}\\ \hline
 \text{irreducible}&\sm{i&1\\1&i+1}&\sm{i&1\\1&i+1}\\[2pt]
 \text{Jordan block},\ \nu=2&\sm{i&1\\0&i}&\sm{i&0\\1&i}.
 \end{array}
\end{equation}
Take $s_0\equiv i'\pmod2$. We claim that
\begin{equation}\label{eq:G}
                                2r\mid G
\end{equation}
in both cases of \eqref{eq:binary-blocks}. Take $F=x^4+1$, $c=0$ in
\eqref{eq:A} and denote the resulting matrix by $X$. Modulo two
we have $T=s_0+SH_{44}=0$, $p=e_3$, $b=0$ in \eqref{eq:p-b},
and $U=I$, $y_F=0$. Thus $X$ reduces to the coordinate cycle.
Expanding $\det(xI-\gamma X-rXH)$ to first order in $r$ and using
$\chi_{\gamma X}=x^4+\gamma^4$, we obtain from \eqref{eq:error}
\[
       G/r\equiv \lambda_1\tr(X^3H)+\lambda_2\tr(X^2H)+\lambda_3\tr(XH)\pmod2 .
\]
For the irreducible plane $\lambda=(0,1,0)$ modulo two and $X^2$
exchanges the blocks, so the middle trace vanishes. For the Jordan
block $\lambda=(1,0,1)$ modulo two and both outer traces are one.
This proves \eqref{eq:G}.

\smallskip
\noindent\emph{When $\lambda_1$ is even.}
For the noninvariant plane with $\nu=2$ choose $\eta=\eta'=1$
modulo two and translate $e_3$ to make $b_0=1$, $j_0=0$ modulo two.
We treat this case and the irreducible plane together, starting with
$s_0\equiv i'\pmod2$. Allow the changes $e_1\mapsto e_1+ye_2$,
$e_3\mapsto e_3+z_0e_1$ with $y,z_0$ even. Our aim is to make
$Z/W$ divisible by $2\tau$ when $u=0$. By \eqref{eq:start4} it
suffices to arrange
\begin{equation}\label{eq:two-lift}
                                A=2\tau B .
\end{equation}
In each case we solve for one parameter and keep the other free.
\[
 \begin{array}{c|ccc}
   &\lambda\bmod2&\text{variable to lift}&\text{free variable}\\ \hline
   \text{noninvariant},\ \nu=2&(0,1,1)&s_0&z_0\\
   \text{irreducible}&(0,1,0)&y&s_0
 \end{array}
\]
After division by $h$, the left hand side of $A-2\tau B=0$
reduces to $\lambda_1$. Its derivatives in the two indicated variables
are $1,0$ modulo two, respectively. In the first row this follows
from \eqref{eq:R4} and in the second from \eqref{eq:plane}.
Thus we may vary the free parameter by even integers and lift the
other one. Along this lift $\lambda_2,\lambda_3,i+s_0$ all have derivative one
modulo two. Indeed the lifted variable has derivative zero and in
the first row $z_0$ changes $i,b_0$ by $-\eta z_0,-\eta'z_0$. In the second
row, by varying $s_0$ by two if necessary we may therefore take
$D/h\equiv2\pmod4$, since $D/h$ reduces to $\lambda_3$ as a function.

We can also assume $B\neq0$. Write $a_0=\gamma+ri$. In \eqref{eq:Ufour}
we have $D_1=ra_0\eta'-r^2b_0\eta$ and $K=a_0D_0+rb_0D_1$.
The second column of $\adj(U)$ gives
\[
  B=\lambda_2(1-SD_0/K)-\lambda_3 SD_1/K,\qquad
  1-SD_0/K=1-S/a_0+\frac{Srb_0D_1}{a_0K}.
\]
Since $r\mid D_1$, we obtain
\begin{equation}\label{eq:Btwo}
       B/r\equiv \lambda_2\left(\frac{\gamma-\gamma^{-1}}r+i+s_0\right)
                         +\eta'\lambda_3\pmod2 .
\end{equation}
This equality holds for the functions of the parameters after
clearing unit denominators. If the right side vanishes, its derivative
along the lift is one in either row of the table. Thus changing the
free variable by four changes $B/r$ by four modulo eight, while
preserving the preceding choices.

Now take $u=j=0$ and $v=2$. Choose $W\equiv1\pmod4$ with
\[
                W^2=\frac C{1+2(2\tau)^2},\qquad w=KB/W .
\]
The square root exists since the right hand side is one modulo eight.
Then $f_1=Z=2\tau W$, $f_2=2-(W-1)/2$ is even and $f_3=0$. Thus
the coefficient congruences hold and $\Delta/h\equiv D/h\pmod4$.
In the first row this is a unit. In the second row it is twice a
unit, but $2r\mid\Psi(F)$ by \eqref{eq:G}, \eqref{eq:two-lift} and
$r\mid B$. In both cases varying $j$ by multiples of $\tau$ suffices.

\smallskip
\noindent\emph{The Jordan block with $\nu=2$.}
Here $\lambda=(1,0,1)$ modulo two and \eqref{eq:Btwo} gives
$2r\mid B$. Use \eqref{eq:Rzero} with $Z=u=1$ and $j=-1$. We have
$4\mid a$, so $4\mid f_1,f_2$ and
$\Delta/h\equiv(A+D)/h\pmod4$. Negating $e_2$ changes the last
quantity by two modulo four. Indeed $\lambda_1$ stays fixed modulo four
since $j_0,\eta'$ are even, $\lambda_3$ changes by two since $b_0$ is odd,
and $U$ stays fixed modulo eight. Choose the orientation
giving $\Delta/(2h)$ odd. As $h$ is twice a unit and $4\mid f_1,f_2$,
\eqref{eq:G} gives $2r\mid\Psi(F)$, as required.

This finishes the proof of Proposition~\ref{prop:four-local}. The
orientation chosen at two can be used at all odd primes, since their
constructions allowed either orientation.\qed

\section{Completing the proof in dimension four}\label{sec:four}

We now choose the basis and $z$ globally. Outside a fixed finite
set of primes there are three possible denominators. We must
control $w$ in the remainder $W+Zx$, $\Delta$ in the solution for
$j$, and $v$ in $\Lambda=(W-1)/v$. We do so in that order.

\subsection{The remaining fixed primes}
Apply Proposition~\ref{prop:basis} to approximate the bases of
Proposition~\ref{prop:four-local}, taking $|K|>5$. To choose $z$ in
\eqref{eq:square}, put
\[
                 \alpha=-1/r,\qquad c_*=\lambda_*\adj(U)e_1 .
\]
By Proposition~\ref{prop:basis}$(iii)$, $c_*$ is a nonzero square
and $\alpha\neq\beta$ modulo $K$. Since $T\equiv\alpha\pmod S$,
this gives $(K,S,\beta-T)=1$. Modulo $K$ the rows of $\adj(U)$
are multiples of evaluation at $\beta$. Thus \eqref{eq:L} gives
\begin{equation}\label{eq:shared}
        (A,B,D)\equiv(1,\alpha,\alpha^2)
                   -z^2c_*(1,\beta,\beta^2)\pmod K .
\end{equation}
Choose $z$ a unit modulo $K$ making $A,B$ units. This excludes
at most four nonzero classes.

Outside $rK$ only finitely many primes can divide both $A$ and $B$,
by a B\'ezout identity for $\cL_1,\cL_2$ as polynomials in $S$.
Take $z$ divisible by these primes and by the primes dividing six
but not $r$. Then $A$ is a unit there since $A(0)=1$. At primes
dividing $r$, approximate the values of $z$ from
Proposition~\ref{prop:four-local}. In the resulting progression
choose $z\neq0$ with
\begin{equation}\label{eq:ABDE}
                         ABDE(B^2-CE)\neq0 .
\end{equation}
Indeed $E$ is not identically zero by Proposition~\ref{prop:basis}
and the other factors are nonzero at $S=0$. The matrix $R$ is
primitive at every prime dividing $r$ by construction. Elsewhere
a common prime divisor of the entries of $\lambda$ would divide
both $A$ and $B$, since $SU^{-1}=z^2\adj(U)$ is integral.

Let $\mathcal B$ be the set of primes dividing $30rKzABDE$.
We take $b=0$ and keep the local solutions at the primes dividing
$r$, where $U_0$ is integral since $z$ is a unit. At each remaining
$\ell\in\mathcal B$ we choose units $v,w$ so that $u,\omega,\Lambda,U_0$
are integral, $\Delta\neq0$ and $\Psi(F)=0$ has an integral solution
$j$. We must also meet \eqref{eq:tests} and \eqref{eq:qtests} at the
primes dividing $S$.

\smallskip
\noindent\emph{The common prime $|K|$.}
Take $q=(x-\alpha)(x-\beta)$ modulo $K$. By
\eqref{eq:shared} the norm equation becomes
\[
          z^2w^2=(B-A\alpha)(B-A\beta)
                   =z^2c_*(\alpha-\beta)^2\pmod K .
\]
Choose a unit solution $w$ and lift $v,w$, computing $u$ by
\eqref{eq:omega}. The remainder $K\bar\omega$ vanishes modulo $K$,
so the evaluations hold for $F$ as well as for $q$. By
\eqref{eq:error} and \eqref{eq:evalS}, $K\mid\Psi(F)$ for every $j$,
hence $K\mid\Delta$. Since $\partial\Delta/\partial w=2z^2w/A$
is a unit, we can choose the next digit of $w$ to make $\Delta/K$
a unit. This gives an integral $j$.

\smallskip
\noindent\emph{The primes dividing $z$.}
Here $A,B$ are units and $B/A\equiv\alpha=-1/r\pmod S$.
Take any unit $w$ avoiding $\Delta=0$ and choose
$v\equiv B^2/A^2\pmod S$. Then $q\equiv(x-\alpha)^2\pmod S$ and
\begin{equation}\label{eq:trace-omega}
            \tr\omega=\frac{B^2+z^2w^2-A^2v}{Bw}\equiv0\pmod S.
\end{equation}
Thus $\bar\omega(\alpha)\equiv0\pmod S$ and $U_0$ is integral, since
$\bar\omega^2=(\tr\omega)\bar\omega-z^2$ and $K$ is a unit.
The required evaluations hold.

Fix $j=0$ and replace $v$ by $v+Sy$. Modulo $S$ the derivative
of $q(\alpha)$ with respect to $v$ is $1-\alpha A/B\equiv0$,
whereas that of $K\bar\omega(\alpha)$ is $-KA^2/(Bw)$, a unit.
Since $q(\alpha)\equiv0\pmod S$, the latter is also the derivative
of $F(\alpha)$ modulo $S$. By \eqref{eq:L} and \eqref{eq:evalS},
$\Psi(F)/S$ is integral and affine in $y$ modulo $\ell$ with slope
$-KA^2/(\alpha Bw)$. The factor $1/\alpha$ occurs because $\cL$
acts on the change in $F$ divided by $x$. Thus we can lift to a
solution of $\Psi(F)=0$.

\smallskip
\noindent\emph{The other fixed primes.}
If $\ell\mid A$, then $B$ is a unit. Take $v=1$ and
$w\equiv B/z\pmod A$, so that $u$ is integral. Changing $w$ by $Ay$
changes $\Delta$ by $2z^2wy+Az^2y^2$, so we can make $\Delta$ a
unit. At every remaining prime, necessarily at least five, take a
unit $w$ with $z^2w^2\neq E$ in the residue field. Use $v=1$ if $B$
is a unit. Otherwise take $u=0$ and solve for $v$, which is a unit
since $A,z,w$ are units and $\ell\mid B$.

\subsection{Choosing the prime divisors of \texorpdfstring{$v$ and $w$}{v and w}}
Let $v_f,w_f$ be the positive integers supported on $\mathcal B$
with the local valuations of $v,w$ there. As in Lemma~\ref{lem:approx}, write
\[
                 v=v_0p,\qquad v_0=-v_f L_0,\qquad
                 w=w_f\sigma P,\qquad \sigma=\pm1 ,
\]
with $L_0,p,P$ new large primes. To approximate the local values
of $v,w$, we must choose $p,\sigma P$ in reduced progressions.
Choose $L_0$ first by Dirichlet's theorem so that
$p\equiv3\pmod4$ and $p\not\equiv1\pmod\ell$ for every odd
$\ell\in\mathcal B$. Modulo $L_0$ require $p\not\equiv0,1$ and
$w\equiv B/(Kz^2)$.
For large $L_0$, \eqref{eq:ABDE} makes $\Delta$ a unit there.
At $b=0$, evaluating the norm at $x=0$ gives $W\equiv Kz^2w/B\equiv1$
modulo $L_0$. Add $L_0$ to $\mathcal B$.

Take an even $M>0$ such that $b\equiv0\pmod M$ preserves all these
conditions to the required precisions. This is possible since $U_0$
is an integral unit of norm one at every fixed prime. As in the proof
of Lemma~\ref{lem:approx} we can use the orders of the groups
$\GL_2$ over fixed residue rings, allowing extra precision for the
divisions by $v,w$ and $\Delta$.

To clear the denominators at $P$ and $p$, respectively, we require
\begin{equation}\label{eq:last4}
                   p\equiv c=\frac{B^2}{A^2v_0}\pmod P,\qquad
                   \leg{Kz^2w/B}{p}=1 .
\end{equation}
Since $c<0$, Corollary~\ref{cor:power} gives the sign $\sigma$,
with fixed rational factor $Kz^2w_f/B$. Take $N$ as in
Lemma~\ref{lem:order}. We can choose $N$ primes $P_i$ with
$w_i=w_f\sigma P_i$ so that outside $\mathcal B$ the numbers
$P_i(z^2w_i^2-E)$ are pairwise coprime and prime to $M$.
At each prime outside $\mathcal B$ dividing $M$ or a previous
product, exclude zero and at most two other classes, then apply
Dirichlet's theorem. Take $P_i$ larger than all previous prime
factors and avoid $\Delta=0$. Also $P_i\nmid z^2w_i^2-E$ since
$P_i\nmid E$.

\subsection{Two uses of a double root}
Fix a candidate and omit the subscript $i$. We first make $W,Z$
integral at $P$ by refining \eqref{eq:last4} to
\begin{equation}\label{eq:denom-w}
       v\equiv\frac{B^2-2Bwz}{A^2}\pmod{P^2},\qquad
       2b+1\equiv0\pmod P .
\end{equation}
This still avoids zero and one for $p$ modulo $P$ since $c<0$ and
$P$ is large. By \eqref{eq:trace-omega}, $\tr\omega$ is integral at
$P$ and is $2z$ modulo $P$. In the order $\Z_P[\bar\omega]$ we thus
have $(\bar\omega-z)^2\equiv0\pmod P$. By the binomial theorem and
\eqref{eq:denom-w}, $\bar\omega^{2b+1}$ is scalar modulo $P$ in this
order. Consequently it lies in
\[
                     \Z_P+P\Z_P\bar\omega=\Z_P[x]/(q)
\]
inside the rational quadratic algebra, since $A$ is a unit and
$\nu_P(w)=1$. Thus $W,Z$ are integral at $P$.

We next ensure integrality of $j$ at every new prime dividing
$\Delta$. Let $\ell^\nu\parallel z^2w^2-E$ with $\ell\notin\mathcal B$.
Work modulo $\ell^\nu$. The values $\xi=(B\pm zw)/A$ are units since
their product is $D/A$. Their squares are distinct modulo $\ell$
since their sum and difference are units. Choose one with
$\xi^2\not\equiv v_0\pmod\ell$ and impose $v\equiv\xi^2\pmod{\ell^\nu}$.
Thus $p$ again avoids zero and one modulo $\ell$. Since
$(B-A\xi)^2=z^2w^2$, we get $u=-2\xi$ and $q=(x-\xi)^2$. Modulo $q$,
\[
                     \bar\omega=\frac{B-A\xi}{w}+\frac A w(x-\xi),
                     \qquad (x-\xi)^2=0 .
\]
Raising to the power $2b+1$ in \eqref{eq:power4} gives
\begin{equation}\label{eq:double}
                W+\xi Z=K(B-A\xi)/w,\qquad Z=(2b+1)KA/w .
\end{equation}
Since $\Delta=0$ modulo $\ell^\nu$, by \eqref{eq:coeff4} we have
\[
           v\Psi(F)=AvZ-(Au+B)W+Au+B+v(Bv+Du+G).
\]
Eliminating $W$ by \eqref{eq:double} leaves the unit $\xi(B-A\xi)$
as coefficient of $Z$. Since $2KA/w$ is also a unit, there is
exactly one class of $b$ modulo $\ell^\nu$ for which
$\Psi(F)\equiv0\pmod{\ell^\nu}$.

\subsection{The last congruence}
\begin{proof}[Conclusion of the proof of Theorem~\ref{thm:four}]
It remains to arrange $W\equiv1\pmod p$. For each candidate the
conditions on $b$ give a class $b_i$ modulo an even $M_i$.
The new prime divisors are disjoint, so the conditions on $p$
combine into one reduced progression avoiding one modulo each odd
prime dividing its modulus. Since $p\mid v$, evaluation at $x=0$
modulo $p$ gives
\[
          K\bar\omega=Kz^2w_i/B,\qquad
          U_0=z^2w_i^2/B^2 .
\]
Apply Corollary~\ref{cor:power} with $s=2$, $C=K^2z^2$ and
$W_i=Kz^2w_i/B$. The number $W_i^2/C=z^2w_i^2/B^2$ is a rational
square. We get $p,i$ and $b\geq0$ in the required class with
$W\equiv1\pmod p$ in \eqref{eq:power4}.

The congruences at the prime divisors of $AB$ give $u\in\Z$.
The coefficients $W,Z$ are integral at $P_i$ by the first double
root calculation, at the fixed primes by construction and everywhere
else by \eqref{eq:power4}. Since $W\equiv1$ modulo both $v_0$ and
$p$, we have $\Lambda\in\Z$. As $\Delta\neq0$, the equation
$\Psi(F)=0$ has a unique rational solution $j$. It is integral
at the fixed primes by construction and at the other primes dividing
$\Delta$ by the second double root calculation. Thus $F,q\in\Z[x]$.

The choices at the primes dividing $rS$ give the congruences of
Proposition~\ref{prop:criterion}. Since \eqref{eq:quartic} gives
$\Res(F,q)=KS$, the proposition yields the desired commutator.
\end{proof}

\section{Dimension three}\label{sec:three}

In dimension three we can fix $F=x^3-1$ at the outset. A matrix
in $\SL_3(\Z)$ has order three precisely when its characteristic
polynomial is $F$. Thus for $g\in\SL_3(\Z)$ we seek $A,B=Ag$ with
$\chi_A=\chi_B=F$ and $AY=YB$ for some $Y\in\SL_3(\Z)$, since then
$g=[A^{-1}Y^{-1},A]$.

The alternating recurrence in Section~\ref{sec:recurrence} allows us
to take a factor of order three even when $\chi_g$ splits over $\Q$.

\subsection{The two conjugacy classes}
\begin{lemma}\label{lem:rank3}
In $\SL_3(\Z)$ two elements $A,B$ of order three are conjugate
if and only if
\[
                   \rank_{\F_3}(A-I)=\rank_{\F_3}(B-I).
\]
There are exactly two such classes, of ranks one and two.
\end{lemma}

\begin{proof}
Choose a primitive row $f$ with $fA=f$ and a column $e$ with $fe=1$.
On $\ker f\oplus\Z e$ we have
\[
                    A=\mat{D&y\\0&1},\qquad D^2+D+I=0 .
\]
Letting a primitive cube root $\zeta$ act by $D$ makes $\ker f$ a
torsion-free module of rank one over the Euclidean ring $\Z[\zeta]$.
Thus $\ker f$ has a $\Z$-basis $v,Dv$.

Replacing $e$ by $e+u$ with $u\in\ker f$ changes $y$ by $(D-I)u$.
The quotient $\ker f/(D-I)\ker f$ has order three and is generated
by the image of $v$, since $Dv$ has the same image. Changing the sign
of $v$ if necessary, we obtain the two representatives
\[
                       \mat{0&-1&j\\1&-1&0\\0&0&1},\qquad j=0,1.
\]
After subtracting $I$ their ranks modulo three are one and two,
respectively. Negating a conjugating matrix if necessary makes its
determinant one.
\end{proof}

\subsection{The trace equations}
By Lemma~\ref{lem:rankone} we may assume that $g$ is cyclic over
$\Q$, since otherwise some eigenspace over $\C$ has dimension at
least two. We retain $r$ from \eqref{eq:level} and use new notation
for the rest of this section. We will choose a basis in which
\begin{equation}\label{eq:form3}
    g=\mat{i&d&c\\m&e&b\\0&r&a},\qquad
    m>0,\qquad r\mid m,\qquad g\equiv aI\pmod r .
\end{equation}
For integers $p,s$ with $s\neq0$ and $s\mid p^2+p+1$, put
\[
    A_0=\mat{j&q&0\\s&p&0\\0&0&1},\qquad
    j=-1-p,\qquad q=-\frac{p^2+p+1}{s}.
\]
The upper left block has trace $-1$ and determinant one. Thus we
can take $A=A_0+(v,u,0)^t e_3^t$ with $\chi_A=F$ for any $u,v$.
We use these two entries to arrange $\chi_B=F$.

Put $B_0=A_0g$ and write $B_0e_1=(z,H,0)^t$, where
$z=ij+mq$ and $H=is+mp$. Computing the trace and the sum of the
principal two by two minors gives
\[
                \chi_B=\chi_{B_0}-rx\big(Hv+(x-z)u\big).
\]
Since $B_0\equiv aA_0\pmod r$ and $a^3\equiv1\pmod r$, the polynomial
$E=(\chi_{B_0}-F)/(rx)$ is integral of degree at most one. For
$H\neq0$ we therefore have $\chi_B=F$ if and only if
\begin{equation}\label{eq:trace3}
        u=[x]E=-\frac{a+ep+ds+z}{r},\qquad v=\frac{E(z)}{H}.
\end{equation}

\subsection{An alternating recurrence}\label{sec:recurrence}
The remaining condition is $H\mid E(z)$. To allow for a factor of
three needed when matching the ranks, write
\[
       m=\delta h,\qquad s=\delta S,\qquad
       H=\delta D,\qquad D=hp+iS,\qquad \delta\in\{1,3\}.
\]
Since $pj-sq=1$, we have $Sz=jD-h$. Also $D\mid\chi_{B_0}(z)$ by
the first column of $B_0$. Thus if $(D,rSh)=1$, then $(D,z)=1$ and
\[
            D\mid E(z)\quad\Longleftrightarrow\quad
            D\mid z^3-1\quad\Longleftrightarrow\quad D\mid S^3+h^3 .
\]
The following lemma takes care of the divisibilities for $q$ and
$v$ up to the factor $\delta$.

\begin{lemma}\label{lem:recurrence}
Let $h\geq1$ and $(i,h)=1$. There exist nonzero integers $S,D$ with
$(S,h)=(D,Sh)=1$ and $S\equiv1\pmod3$ such that
\[
               p=\frac{D-iS}{h}\in\Z,\qquad
               S\mid p^2+p+1,\qquad D\mid S^3+h^3 .
\]
If $3\mid h$, the residue of $p$ modulo three can be chosen arbitrarily.
Otherwise, for either sign $\eta$, we may require $D\equiv\eta(1+h)\pmod3$.
\end{lemma}

\begin{proof}
As $(S,h)=1$ and $D\equiv hp\pmod S$, we need $S\mid D^2+hD+h^2$.
Since $S^3+h^3=(S+h)(S^2-hS+h^2)$, put $D=x_0$, $S=x_1$ in
\begin{equation}\label{eq:rec3}
            x_{j-1}x_{j+1}=x_j^2+t_j x_j+h^2,\qquad t_j=(-1)^j h .
\end{equation}
We need $x_{-1}$ integral, but a denominator in $x_2$ is harmless
if it divides $S+h$.

\smallskip
\noindent\emph{The terminal values.}
Let $N_0=24h$. We will choose an even $k\geq2$, a prime $P$ and an
integer $L\neq0$ with $(P,L)=(PL,N_0)=1$ satisfying
\begin{equation}\label{eq:term3}
                 L\mid P^{k-1}+h,\qquad
                 P\mid 1+w+w^2,\qquad w=hL^{k-1}.
\end{equation}
Start with $x_k=L^{1-k}$ and $x_{k-1}=PL^{2-k}$ and apply
\eqref{eq:rec3} backwards to $x_{-1}$. No term vanishes, since the
quadratic on the right is positive. The quantity
\begin{equation}\label{eq:invariant3}
 c=\frac{x_j^2+x_{j+1}^2+t_jx_j+t_{j+1}x_{j+1}+h^2}{x_jx_{j+1}}
  =\frac{x_{j-1}+x_{j+1}+t_{j+1}}{x_j}
\end{equation}
is independent of $j$, by $t_{j-1}=t_{j+1}$. At the terminal pair the
second divisibility in \eqref{eq:term3} shows that $c\in\Z[1/L]$.
Indeed the only possible additional denominator is $P$ and
$L^{2k-2}(x_k^2+hx_k+h^2)=1+w+w^2$. By the linear recurrence in
\eqref{eq:invariant3}, all terms belong to $\Z[1/L]$.

At primes dividing $L$ put $y_j=L^{j-1}x_j$. Thus $y_k=1$, $y_{k-1}=P$, and
\[
              y_{j-1}y_{j+1}
                =y_j^2+t_jL^{j-1}y_j+h^2L^{2j-2}.
\]
Dividing successively by units gives $y_j\equiv P^{k-j}\pmod L$
for $1\leq j\leq k$. In particular $S=y_1\equiv-h\pmod L$ by
\eqref{eq:term3}. At $j=1$ the same recurrence gives $y_0$ integral
at these primes, so $D=Ly_0$ is integral as well. Now
\[
          D^2+hD+h^2=Sx_{-1},\qquad S^3+h^3=D(S+h)x_2 .
\]
At the primes dividing $L$ the first identity gives integrality of $x_{-1}$
since $S$ is a unit, and $(S+h)x_2=(S+h)y_2/L$ is integral.

\smallskip
\noindent\emph{The required residues.}
Take $M_0$ to be twice a common multiple of the orders of
$(\Z/N_0)^\times$ and $\GL_3(\Z/N_0)$. For $k\equiv2\pmod{M_0}$,
the terminal pair and $c$ have the same residues modulo $N_0$ as for
$k=2$. Two steps of the linear recurrence act on $(x_{j+1},x_j,1)^t$
by a fixed invertible matrix modulo $N_0$ for $j$ odd. Thus the extra
$(k-2)/2$ pairs of steps leave the residues of $S,D$ unchanged.

Require $P\equiv1$ and $L\equiv J$ modulo $N_0$ for a unit $J$.
Computing with $k=2$ gives
\[
                S\equiv1,\qquad D\equiv J(1-h+h^2)\pmod{N_0}.
\]
If $3\mid h$, choose $J$ with $J(1-h+h^2)\equiv i+hp_0\pmod{3h}$
where $p_0$ is the desired residue. Otherwise take $J\equiv i\pmod h$ and
$J\equiv-\eta\pmod3$, using $1-h+h^2\equiv-(1+h)\pmod3$ in this
case. In both cases we can take $J$ to be a unit modulo $N_0$.
Thus $D\equiv iS\pmod h$, the residues modulo three are as required
and $(SD,h)=1$. Any common prime of $S,D$ divides $h$ since
$S\mid D^2+hD+h^2$, so $(S,D)=1$.

\smallskip
\noindent\emph{Choosing the primes.}
Let $\chi$ be the quadratic character modulo $N_0$ giving
$\leg{-h}{\ell}$. Put $\sigma=\chi(J)$ and choose a large prime
$R\equiv-\sigma J\pmod{N_0}$. Since $\chi(-1)=-1$, we have
$\leg{-h}{R}=-1$. We will take $L=\sigma R\ell$ for a prime
$\ell\equiv-1\pmod{N_0}$, so that $L\equiv J\pmod{N_0}$ and
$\leg{-h}{\ell}=-1$.

By Dirichlet's theorem choose $N$ distinct large primes $P$, with
$N$ as in Lemma~\ref{lem:order}, such that
\[
                 P\equiv1\pmod{N_0},\qquad P\equiv-h\pmod R .
\]
For each $P$ put $M_P=\operatorname{lcm}(M_0,R-1,P-1)$ and require
$h\sigma R\ell\equiv\zeta\pmod P$ for a nontrivial cube root of
unity $\zeta$. Both such roots are squares, and we can choose one
so that $\ell\not\equiv1\pmod P$. By quadratic reciprocity and
$P\equiv1\pmod{24h}$,
\[
       \leg{P}{\ell}=\leg{\ell}{P}=\leg{R}{P}=\leg{P}{R}
                    =\leg{-h}{R}=-1=\leg{-h}{\ell}.
\]
The primes $P$ are multiplicatively independent. Apply
Lemma~\ref{lem:order} to these primes, the integers $M_P$ and the
combined progression for $\ell$. We obtain $\ell>R$ and $P$ such that
$P^{M_P}$ generates the squares modulo $\ell$. Since $-h/P$ is a
square there, we can take $k=2+jM_P$, $j\geq0$, with
$P^{k-1}\equiv-h\pmod\ell$. The same congruence holds modulo $R$,
and $hL^{k-1}\equiv\zeta\pmod P$. This gives \eqref{eq:term3}.
\end{proof}

\subsection{Choosing the basis and matching the ranks}
\begin{proof}[Proof of Theorem~\ref{thm:three}]
Write $g=aI+rH_0$ as in \eqref{eq:level}. By
Corollary~\ref{cor:pair} we can take a row $f$ with $f,fH_0$
primitive and
\[
                   D_0(f)=\det\mat{fH_0^2\\fH_0\\f}>0 .
\]
We can take $f$ in any class modulo nine for which $f,fH_0$ are
independent modulo three. Indeed $D_0$ is a nonzero homogeneous
cubic by cyclicity, so in Lemma~\ref{lem:avoid} we may use the
open cone $D_0>0$.
Complete $fH_0,f$ to the last two rows of a matrix in $\SL_3(\Z)$.
We have $fg=rfH_0+af$, and in this basis of the dual lattice the first
coordinate of $fH_0^2$ is $D_0(f)$. This gives \eqref{eq:form3}
with $m=rD_0(f)$ and $(m,i)=1$. Any such completion modulo three
lifts, since we can add multiples of the last two rows to the first.

Take $\delta=1$ or, if $3\mid m$, possibly $\delta=3$. Apply
Lemma~\ref{lem:recurrence} with $h=m/\delta$ and take $s=\delta S$.
We will use $\delta=3$ only under the conditions
\begin{equation}\label{eq:special3}
       g\equiv I+rE_{32}\pmod3,\qquad 3\nmid rD,\qquad p\equiv1\pmod3 .
\end{equation}
Thus $q$ is integral, since for $\delta=3$ we have
$p^2+p+1\equiv3\pmod9$ and $3\nmid S$. As $r\mid h$ in both cases,
$(D,rSh)=1$ and the lemma gives $D\mid E(z)$. Thus $v$ is integral
for $\delta=1$.

When $\delta=3$, \eqref{eq:special3} gives $u\equiv0$, $z\equiv1$ and
$B_0-I\equiv rE_{32}+qE_{12}$ modulo three. The last matrix has rank
one, so $9\mid\det(I-B_0)=rE(1)$. Since $E(z)=E(1)+u(z-1)$, we
have $9\mid E(z)$ as well. Thus $v=E(z)/(3D)$ is integral and
divisible by three.

We have arranged $\chi_A=\chi_B=F$. To match the ranks in
Lemma~\ref{lem:rank3} we now specify the basis and the residues
in Lemma~\ref{lem:recurrence}.
If $3\mid r$ then $g\equiv I\pmod3$ and $\delta=1$ works. Otherwise
we may choose $a$ freely modulo three by adding a multiple of $r$.
This changes $H_0$ by a scalar and leaves $D_0(f)$ unchanged.
We work over $\F_3$. Put $T=\tr g$ and $V=\tr(g^{-1})$.
We use the minors $rH$ of $B-I$ and $(j-1)u-vs$ of $A-I$.

\smallskip
\noindent\emph{Cyclic reduction.}
Suppose $g$ is cyclic over $\F_3$ and
$(T,V)\neq(1,1)$. Inverting $g$ if necessary,
we can assume $V\neq1$. Indeed if $g^{-1}=[X,A]$ then
$g=[X^{-1},XAX^{-1}]$. Take $a=0$ and $f$ cyclic modulo three,
choosing its sign so that $m=1$. Adding a multiple of the second
coordinate row to the first gives $i=0$, and then adding a multiple
of the third gives $d=0$. Hence
\[
                g=\mat{0&0&c\\1&T&b\\0&r&0},
                \qquad rb=-V,\qquad rc=1.
\]
Take $\delta=1$ and $\eta=-1$ in Lemma~\ref{lem:recurrence}. Then
$D=H=s=p=j=1$, $q=z=0$, and $rv=V-1\neq0$ by \eqref{eq:trace3}.
Both ranks are two.

\smallskip
\noindent\emph{A complementary invariant line.}
If $T=V=1$, the characteristic polynomial is $(x-1)(x^2+1)$.
Take the plane of rows killed by $g^2+I$. For a nonscalar
involution $g$, take the span of two eigenvectors of opposite
signs in the dual space. In either case the restriction to the plane
is nonscalar of trace zero and there is a complementary invariant
line. Take $a=0$, $f$ cyclic on the plane, and the first coordinate
row on the line, scaled to give the required determinant. Thus
$a=e=c=d=m=0$ and $i=\pm1$. Take $\delta=1$ and $p=0$
modulo three, which is possible since $3\mid m$ over $\Z$. We get
$s=1$, $j=q=-1$, $H=i$, $z=-i$, $ru=i$, $rv=-i$. Both displayed
minors are nonzero.

\smallskip
\noindent\emph{A transvection.}
It remains to treat a nonscalar reduction with quadratic minimal
polynomial. An irreducible quadratic would make the dimension even,
and two distinct roots give an involution. A repeated root must be
one by the determinant. Thus $g=I+N$ with $\rank N=1$ and $N^2=0$.
Take $a=1$, $fN\neq0$ and the first coordinate row killed by $N$.
Then $g=I+rE_{32}$ modulo three. Take $\delta=3$.
The residue of $f$ modulo nine determines $h=m/3$ modulo three.
If this is nonzero we choose the sign of $f$ before lifting so
$h\equiv1\pmod3$ and take $\eta=1$. Otherwise we require
$p\equiv1\pmod3$. Since $i=1$, both choices give \eqref{eq:special3}.
Consequently $A=I+qE_{12}$ and $B=I+rE_{32}+qE_{12}$ modulo
three, with $q\neq0$. Both ranks are one.

By Lemma~\ref{lem:rank3} there is a $Y\in\SL_3(\Z)$ with $AY=YAg$.
This proves Theorem~\ref{thm:three}.
\end{proof}

\begin{proof}[Proof of Theorem~\ref{thm:main}]
Theorem~\ref{thm:three} gives the result for $n=3$,
Theorem~\ref{thm:four} for $n=4$ and Theorem~\ref{thm:large} for
$n\geq5$.
\end{proof}

\section{How many conjugacy classes are needed?}\label{sec:classes}

If $g=[X,Y]$, then $gA$ is conjugate to $A$ in $\SL_n(\Z)$
both for $A=Y$ and for $A=YXY^{-1}$, since in the latter case $gA=X$.
Suppose $p\equiv1\pmod n$ is prime and $g\equiv\gamma I\pmod p$,
where $\gamma$ has order $n$ modulo $p$. Multiplication by $g$ scales
the coefficient of $x^i$ in $\chi_A$ by $\gamma^{n-i}$ modulo $p$.
Hence
\begin{equation}\label{eq:force}
             \chi_X\equiv\chi_Y\equiv x^n+(-1)^n\pmod p.
\end{equation}
We will combine this scalar reduction with conditions modulo powers
of two and three. These lift simultaneously to $\SL_n(\Z)$ by
elementary generation over $\Z/\ell^a$ for primes $\ell$ and the
Chinese remainder theorem applied to the elementary matrices.

\begin{proposition}\label{prop:necessary}
Let $\cC$ be a finite union of conjugacy classes in $\SL_3(\Z)$.
Every element of $\SL_3(\Z)$ can be written as $[X,A]$ with
$A\in\cC$ if and only if $\cC$ contains both conjugacy classes of
elements of order three.
\end{proposition}

\begin{proof}
Sufficiency follows from Theorem~\ref{thm:three}. For necessity,
take a prime $p\equiv1\pmod3$ larger than the absolute values of all
the coefficients of the finitely many characteristic polynomials
occurring in $\cC$. Impose the scalar reduction above. By
\eqref{eq:force}, any $A\in\cC$ for which $gA$ is conjugate to $A$
satisfies $\chi_A=x^3-1$.

First take $g$ modulo three to be the companion matrix of
$x^3-x-1$. It has no nonzero fixed vector. If $A-I$ has rank one
modulo three then $A$ and $gA$ each fix a plane pointwise, and their
intersection gives a nonzero fixed vector of $g$. Thus we need the
class of rank two.

To force the other class, choose a second $g$ satisfying the same
scalar congruence at $p$ and
\[
                  g\equiv-2I+3uw\pmod{27},\qquad
                  u=e_1,\quad w=(3,0,1).
\]
This matrix has determinant $28\equiv1\pmod{27}$. Since $A^3=I$,
expansion in the rank one term gives, modulo $27$,
\[
 \begin{aligned}
            x^3-1&=\det(xI+2A-3uwA)\\
                 &=x^3+8-3wA(x^2I-2xA+4A^2)u .
 \end{aligned}
\]
Thus $wAu\equiv wA^2u\equiv0\pmod9$, whereas $wu=3$.
Suppose $A-I$ has rank two modulo three. Then $A$ has one unipotent
Jordan block there. The span of $u,Au,A^2u$ over $\F_3$ is nonzero
and proper, since $w$ annihilates it. It therefore contains the fixed line
and is killed by $(A-I)^2\equiv I+A+A^2\pmod3$. In particular,
$v=(I+A+A^2)u/3$ is integral and fixed by $A$. Since $w$ annihilates
the fixed line, $3\mid wv$, contradicting $3wv\equiv3\pmod9$. By Lemma~\ref{lem:rank3} both classes are necessary.
\end{proof}

\begin{proof}[Proof of Theorem~\ref{thm:unbounded}]
In addition to the scalar reduction at $p$, require
\[
                     g\equiv I+\sum_{i=1}^{n-1}E_{i,i+1}\pmod3.
\]
Then $e_n$ is cyclic modulo three and hence over $\Q$. By
\eqref{eq:force}, it suffices to exclude $\chi_A=x^n+1$ for any $A$
such that $gA=YAY^{-1}$ with $Y\in\SL_n(\Z)$. We choose one further
reduction modulo four.

\smallskip
\noindent\emph{The case $n=2m$ with $m$ odd.}
Take $g\equiv-I\pmod4$ and suppose $\chi_A=x^n+1$. Put $J=A^m$.
Then $J^2=-I$ and $YJY^{-1}\equiv-J\pmod4$.
Letting $i$ act by $J$ makes $\Z^n$ a torsion-free module of rank
$m$ over the Euclidean ring $\Z[i]$. Choose a basis over this ring
and reduce modulo four. On $(\Z[i]/4)^m$, composing $Y$ with complex
conjugation gives a linear map over $\Z[i]/4$. Its determinant over
$\Z/4$ is the norm of its determinant over $\Z[i]/4$, as one sees
by lifting the entries to $\Z[i]$ and extending scalars to $\C$.
Since $\det Y=1$, this norm equals the determinant of conjugation,
namely $(-1)^m=-1$. This contradicts the fact that every odd sum
of two squares is one modulo four.

\smallskip
\noindent\emph{The case where $n$ is a power of two.}
Take $g\equiv I+E_{1n}\pmod4$. Write $w=e_n^t$. Equality of the characteristic
polynomials gives $wA\adj(xI-A)e_1\equiv0\pmod4$.
Expanding at infinity gives $wA^je_1\equiv0\pmod4$ for every $j\geq1$,
and this also holds for $j=0$.

Put $D=A-I$ and $V=\Z^n$. We have $|\det D|=2$ and $D^nV=2V$.
Indeed $D^n$ is even by the binomial theorem and $A^n=-I$, and the
indices agree. Write $e_1=D^jv$ with $j$ maximal, so $j<n$.
Each successive quotient $D^kV/D^{k+1}V$ has order two, generated
by the image of $D^kv$ since $v\notin DV$. Thus $e_1,De_1,\ldots$
generate $D^jV$ modulo $D^{2n}V=4V$. But $w$ annihilates all these
vectors modulo four, whereas $2e_n\in D^jV$ and $w(2e_n)=2$.
\end{proof}

\bibliographystyle{alpha}
\bibliography{commutators-in-SLnZ}

\end{document}